\documentclass[lettersize,journal]{IEEEtran}

\usepackage{amsmath,amssymb,amsfonts}
\usepackage{amsthm}
\usepackage{bm}

\usepackage{graphicx}
\usepackage{xcolor}
\usepackage{algorithm}
\usepackage{algpseudocode}
\usepackage{subfig}           
\usepackage{booktabs}
\usepackage{multirow}
\usepackage{siunitx}
\usepackage{stfloats}
\usepackage{array}
\usepackage{verbatim}
\usepackage{comment}

\usepackage{xurl}  
\usepackage{hyperref}

\def \P {{\mathbf{P}}}
\def \Q {{\mathbf{Q}}}
\def \Rn {{\mathbb R}}
\def \a {{\mathbf a}}
\def \d {{\mathbf d}}
\def \e {{\mathbf{e}}}
\def \g {{\mathbf{g}}}
\def \gb {{\bar{\g}}}

\def \v {{\mathbf{v}}}

\def \r {{\mathbf{r}}}
\def \u {{\mathbf u}}
\def \v {{\mathbf{v}}}
\def \w {{\mathbf{w}}}
\def \x {{\mathbf x}}
\def \y {{\mathbf y}}
\def \z {{\mathbf z}}
\def \p {{\mathbf{p}}}
\def \T {{\mathsf T}}
\def \I {{\mathbf I}}
\def \EE {{\mathbb{E}}}

\def \zero {{\boldsymbol 0}}
\def \cA {{\mathcal{A}}}
\def \cB {{\mathcal B}}
\def \cD {{\mathcal D}}
\def \cO {{\mathcal O}}
\def \Ot {{\tilde{\cO}}}
\def \cR {{\mathcal{R}}}
\def \cF {{\mathcal{F}}}
\def \hx {{\hat{\x}}}
\newcommand{\norm}[1]{{\left\|#1\right\|}}

\newtheorem{lemma}{Lemma}
\newtheorem{theorem}{Theorem}

\newtheorem{assumption}{}

\algnewcommand{\algorithmicparams}{\textbf{Parameters:}}
\algnewcommand{\Parameters}{\item[\algorithmicparams]}
\newcommand{\Et}[1]{\ensuremath{\mathbb{E}_t[#1]}}  % expectation operator
\newcommand{\EEt}[1]{\ensuremath{\mathbb{E}_t #1}}  % expectation operator
\newcommand{\Etb}[1]{\ensuremath{\mathbb{E}_t\left[#1\right]}}  % expectation operator
\newcommand{\eqtext}[1]{\ensuremath{\stackrel{\text{#1}}{=}}} % text above =
\newcommand{\leqtext}[1]{\ensuremath{\stackrel{\text{#1}}{\leq}}} % text above <
\def\BibTeX{{\rm B\kern-.05em{\sc i\kern-.025em b}\kern-.08em
    T\kern-.1667em\lower.7ex\hbox{E}\kern-.125emX}}
\usepackage{balance}
\begin{document}
\title { Stochastic Subspace Descent Algorithms for Non-Convex Black-Box Optimization}
\author{Ayan Kumar Dutta,  Ketan Rajawat
\thanks{The authors are with the Department of Electrical Engineering, Indian Institute of Technology Kanpur, UP, 208016, India  (e-mail: ayan.iitd@gmail.com; ketan@iitk.ac.in). Supplementary material includes the codes  available at \url{https://github.com/ayan-kumar-dutta/Stochastic-Subspace-Descent-Algorithms-for-Non-Convex-Black-Box-Optimization}}}

\maketitle
\begin{abstract}
We consider smooth stochastic non-convex optimization problems in which the objective is the expected loss associated with the output of a black-box system. Such problems arise in machine learning, simulation-based design and parameter estimation, where gradients are unavailable and system evaluations are expensive. Local generative surrogates provide approximate gradients, but learning them in the full parameter space can require many evaluations. To address this issue, we put forth two surrogate-based stochastic subspace descent algorithms, \textsc{SSD-STORM} and \textsc{SSD-AdaSTORM}, that combine local learning in random subspaces with recursive variance reduction. A key ingredient is the construction of a common surrogate around two successive iterates, which provides the coupled gradient estimates required by the momentum update. Under smoothness and surrogate-gradient assumptions, we establish iteration complexities of $\Ot(\alpha/\epsilon^2+\alpha\sigma/\epsilon^3)$ and $\cO(\alpha/\epsilon^3)$, respectively, for obtaining $\EE\|\nabla f(\hat{\x})\|\leq\epsilon$, where $\alpha=d/\ell$ is the ratio of the ambient dimension to the sampled-subspace dimension and $\sigma^2$ is the reduced-gradient variance parameter. The adaptive variant does not require bounded gradients or prior knowledge of the smoothness and variance constants. Numerical experiments on synthetic and real-world benchmarks demonstrate improved target attainment and simulator-evaluation efficiency over the considered baselines.
\end{abstract}


\section{Introduction}
\IEEEPARstart{W}{e} consider stochastic non-convex optimization problems in which the objective is the expected loss associated with the output of a black-box system. Specifically, we seek to solve
\begin{align}
    \min_{\x} f(\x)&:= \EE_{\a \sim q}\EE_{\y \sim p(\cdot \mid \x,\a)}[R(\y)] \label{prob}
\end{align}
where $\x\in\Rn^d$ is the parameter vector, $\a$ represents the
environment, and $\y$ is the system output. The loss function $R$ specifies the desired performance. The distributions $p$ and $q$ are unknown, but samples can be obtained by evaluating the system or its simulator at selected parameter values. We consider the setting where $f$ is smooth, its gradients are unavailable, and system evaluations are expensive. Our goal is to develop algorithms that use these evaluations efficiently to approach a stationary point of $f$.

Problems of this form arise in machine learning, simulation-based design, and parameter estimation, including zeroth-order (derivative free) stochastic optimization for expected-loss minimization in machine learning~\cite{10093035}, robust antenna parameter optimization in cellular networks via adversarial machine learning (AML)~\cite{tekgul}, high-dimensional inverse problems governed by partial differential equations~\cite{breaz2024rml,constantineASdatasets}, and simulation-based wind-farm control~\cite{floris}. For instance, expected-loss minimization in machine learning may have to rely only on function evaluations when explicit gradients are unavailable or computationally prohibitive~\cite{10093035}.  Similarly, antenna settings may be selected using system-level simulations that account for propagation and interference~\cite{tekgul}, antenna geometries can be optimized through repeated electromagnetic simulations~\cite{Zhou2021AAP}, and turbine orientations must be selected to obtain high average power under varying wind conditions~\cite{wes-9-219-2024}. 

In such problems, evaluating a candidate design can require substantial computation, while the resulting observations may also be noisy. The challenge is therefore to obtain useful search directions from a limited number of evaluations, particularly when the parameter vector is high dimensional.

\begin{table*}[!t]
\centering
\caption{Convergence rates and oracle requirements of the proposed and related methods.}
\label{DIL1}
\begingroup
\small
\renewcommand{\arraystretch}{1.18}
\setlength{\tabcolsep}{4pt}
\begin{tabular}{@{}>{\raggedright\arraybackslash}p{0.17\textwidth} >{\raggedright\arraybackslash}p{0.25\textwidth} >{\raggedright\arraybackslash}p{0.30\textwidth} >{\raggedright\arraybackslash}p{0.22\textwidth}@{}}
\toprule
Method & Rate for $\EE\|\nabla f(\hat{\x})\|$ & Main assumptions / setting & Oracle requirements \\
\midrule
\textsc{SSD-STORM} (this work) &
$\Ot\!\left(\sqrt{\alpha/T}+(\alpha\sigma/T)^{1/3}\right)$ &
Assumptions~\ref{as-smooth}--\ref{as-G}: smooth objective; unbiased reduced estimates with variance and mean-square difference bounds; bounded reduced gradients. &
$NM$ simulator evaluations at initialization; $2NM$ per subsequent iteration. \\[3pt]
\textsc{SSD-AdaSTORM} (this work) &
$\cO\!\left((\alpha/T)^{1/3}\right)$ &
Assumptions~\ref{as-smooth}--\ref{as-var}; no bounded-gradient assumption. &
$B_0NM$ simulator evaluations at initialization; $2NM$ per subsequent iteration. \\
\midrule
\textsc{STORM}~\cite{Cutkosky2019_NIPS} &
$\Ot\!\left(T^{-1/2}+\sigma^{1/3}T^{-1/3}\right)$ &
Samplewise smoothness; unbiased stochastic gradients with bounded variance and bounded norms; lower-bounded objective. &
One stochastic gradient at initialization; two coupled stochastic gradients per subsequent iteration. \\[3pt]
\textsc{STORM}$^{+}$~\cite{STORM+} &
$\cO\!\left(T^{-1/2}+\sigma^{1/3}T^{-1/3}\right)$ &
Samplewise smoothness; unbiased stochastic gradients with bounded variance and bounded norms; bounded objective range. &
One stochastic gradient at initialization; two coupled stochastic gradients per subsequent iteration. \\[3pt]
\textsc{AdaSTORM}~\cite{AdaSTORM} &
$\cO(T^{-1/3})$ &
Mean-square smoothness; unbiased stochastic gradients with bounded variance; lower-bounded objective. &
$\lceil T^{1/3}\rceil$ stochastic gradients at initialization; two coupled stochastic gradients per subsequent iteration. \\
\midrule
LGSO~\cite{basepaper} &
No convergence rate established &
Continuous parameters and a differentiable objective; local generative surrogate in ambient coordinates. &
$NM$ new simulator evaluations per local model; nearby historical samples may also be reused. \\
\bottomrule
\end{tabular}
\par\vspace{3pt}
\parbox{\textwidth}{\footnotesize
Rates are stated in terms of the iteration count $T$, with other problem constants fixed; $\Ot$ suppresses logarithmic factors. Here $\alpha=d/\ell$ and $B_0=\lceil(\alpha^2T)^{1/3}\rceil$ for \textsc{SSD-AdaSTORM}. The variance parameter $\sigma^2$ refers to the reduced-gradient bounds in Assumption~\ref{as-var} for the proposed methods and to the stochastic-gradient variance for the first-order methods. In the simulator counts, $N$ is the number of local candidate points per anchor and $M$ is the number of simulator outputs per candidate. The proposed counts follow Algorithms~\ref{alg:single}--\ref{alg:paired}; surrogate training and differentiation use these observations without additional simulator evaluations. Coupled stochastic gradients are evaluated at two successive iterates using the same newly drawn randomness.}
\endgroup
\end{table*}

\subsection{Related Work}
Derivative-free methods address the absence of gradients through function evaluations. Coordinate finite differences estimate the gradient using a number of evaluations proportional to $d$. Simultaneous perturbation stochastic approximation (SPSA) instead uses two perturbed objective evaluations to estimate all gradient components~\cite{Spall1992,Spall1998}. This reduces the evaluation cost of each estimate, although its accuracy still depends on the perturbation scale, observation noise, and dimension. Random-subspace methods provide another way to reduce the number of directions considered at each iteration. Kozak et al.~\cite{Kozak2021SSD} study descent using gradients projected onto randomly sampled subspaces, with each projection obtained from a small number of directional derivatives. Their analysis assumes access to these directional derivatives. For stochastic function observations, the \textsc{StoDARS} method of Dzahini and Wild~\cite{DzahiniWild2026StoDARS} polls directions in random subspaces and establishes convergence and expected-complexity guarantees under probabilistic accuracy conditions. Its updates are determined by function-value comparisons, without constructing a differentiable model of the simulator.

Surrogate-based methods use observed function values or system outputs to construct a model that guides subsequent evaluations. For example, efficient global optimization~\cite{Jones1998} uses a Gaussian-process model and an expected-improvement criterion to
select new evaluation points; see~\cite{Shahriari2016} for a broader review of Bayesian optimization. Other surrogate-assisted methods combine Gaussian-process models with dimension reduction and evolutionary search~\cite{Liu2014_TEC}, or use cooperating particle swarms to balance exploration and local
search~\cite{Sun2017_TEC}. A more closely related approach is local generative surrogate optimization (LGSO)~\cite{basepaper}, which learns a conditional generative model of the simulator output in a neighborhood of the current iterate. Differentiating the loss through this model provides an approximate gradient for updating the parameters. Local training avoids the need to approximate the simulator over the entire parameter domain, and nearby observations can be reused as the iterates move. However, each local model is still learned in the ambient parameter coordinates. Consequently, obtaining adequate local training data can remain expensive as $d$ increases. Moreover, the resulting approximate-gradient iterations in~\cite{basepaper} are studied empirically, without a convergence guarantee.

Variance reduction provides a complementary approach to improving stochastic optimization. The \textsc{STORM} method~\cite{Cutkosky2019_NIPS} combines a stochastic gradient with a recursive correction based on gradients at two successive iterates, evaluated using the same randomness. The \textsc{STORM}$^{+}$ method~\cite{STORM+} adaptively selects both
the step size and momentum parameter without prior knowledge of
the smoothness or gradient-bound constants. \textsc{AdaSTORM}~\cite{AdaSTORM} develops an adaptive schedule that attains an $\cO(T^{-1/3})$ convergence rate in expected gradient norm without requiring bounded gradients or prior knowledge of the smoothness and variance constants. Related momentum-based gradient-tracking schemes have also been
developed for constrained stochastic Frank--Wolfe
methods~\cite{akhtar} and non-convex constrained successive convex approximation~\cite{idrees2}. The \textsc{STORM}, \textsc{STORM}$^{+}$, and \textsc{AdaSTORM}
analyses assume access to stochastic gradients. In the present setting, the gradient estimates must instead be learned from simulator observations, and the estimates used in the recursive difference must be coupled through the surrogate construction.

The remaining challenge is to obtain such coupled estimates while retaining the lower-dimensional local learning problem offered by random subspaces. A surrogate trained only on the affine subspace through the current iterate cannot, in general, represent the previous iterate required by the recursive update. Furthermore, random projection introduces an additional gradient-dependent error, even when the reduced gradients are exact. Thus, both the construction of the paired estimates and the analysis of their errors must account for the changing subspaces.

\subsection{Proposed Approach and Contributions}
This work puts forth two surrogate-based stochastic subspace descent algorithms, \textsc{SSD-STORM} and \textsc{SSD-AdaSTORM}, for solving~\eqref{prob}. At each iteration, we sample an $\ell$-dimensional subspace with an orthonormal basis, where $\ell\ll d$, and learn the local simulator behavior along its directions. The reduced gradient estimate is then lifted to the ambient space and scaled by $\alpha:=d/\ell$. Resampling the subspace allows successive local models to explore different directions in the parameter space.

To obtain the paired estimates required by recursive momentum, we augment the sampled subspace with the displacement between the current and previous iterates. The resulting affine space has dimension at most $\min\{d,\ell+1\}$ and contains the sampled neighborhoods of both iterates. A single generative surrogate is trained using observations from these neighborhoods. The two reduced gradients are then evaluated using the same surrogate, subspace, and gradient-evaluation samples. This construction supplies the coupled estimates needed by the momentum recursion while keeping the dimension of its local parameter coordinates close to $\ell$. The two proposed algorithms use different initialization and parameter schedules. In particular, the \textsc{SSD-AdaSTORM} schedule does not require the smoothness, gradient-bound, or variance constants. Table~\ref{DIL1} summarizes the convergence rates, assumptions, and oracle requirements of the proposed and closely related algorithms.

The key contributions of this work are as follows. (i) We develop a random-subspace surrogate construction, including a common local model around two successive iterates, and use its paired gradient estimates to obtain \textsc{SSD-STORM} and \textsc{SSD-AdaSTORM}. (ii) We establish moment and gradient-tracking bounds that account for both surrogate estimation error and random-subspace projection. Under the stated smoothness and surrogate-gradient assumptions, these yield iteration complexities of $\Ot(\alpha/\epsilon^2+\alpha\sigma/\epsilon^3)$ and $\cO(\alpha/\epsilon^3)$, respectively, for obtaining $\EE\|\nabla f(\hat{\x})\|\leq\epsilon$, where $\sigma^2$ is the variance parameter of the reduced-gradient oracle. The adaptive result does not require a bounded-gradient assumption. (iii) We evaluate the proposed methods on stochastic Rosenbrock and submanifold quadratic benchmarks, an elliptic PDE inverse problem, the Ebola--Liberia benchmark, and stochastic yaw optimization for an 81-turbine wind farm. The results demonstrate improvements in target attainment and simulator-evaluation efficiency relative to the considered baselines.

The rest of the paper is organized as follows. Section~\ref{sec:prelim} details the problem formulation, the surrogate constructions, and the proposed algorithms. Section~\ref{sec:convergence} establishes their convergence guarantees. Section~\ref{sec : exp} presents the numerical experiments, and Section~\ref{sec:conclusion} concludes the paper.

\paragraph*{Notation}
Bold lowercase and uppercase letters denote vectors and matrices, respectively. We use $\|\cdot\|$ for the Euclidean norm, $\cR(\P)$ for the column space of $\P$, and $\EE[\cdot]$ for expectation. The notation $\Ot(\cdot)$ suppresses logarithmic factors.

\section{Problem Statement and Background}
\label{sec:prelim}

\subsection{Problem Statement}
\label{sec:prob-stmt}
We consider a black-box system that, for a given parameter vector $\x \in \Rn^d$ and environment state $\a \in \Rn^E$, produces a random output $\y \in \Rn^n$. Our goal is to select $\x$ to obtain the desired performance on average, as specified by \eqref{prob}. The outer expectation is over the environment variable $\a$, drawn from an unknown distribution $q$, while the inner expectation is over the system output $\y$. Given $\x$ and $\a$, the output follows the unknown conditional distribution $p(\cdot\mid\x,\a)$. The loss function $R$ specifies the performance criterion. 

For a given parameter vector $\x$, we observe a sampled environment--output pair $(\a,\y)$ and the corresponding loss $R(\y)$. We assume that independent samples can be obtained by drawing $\a\sim q$ and evaluating the system to obtain $\y\sim p(\cdot\mid\x,\a)$, but that gradients of $f$ are unavailable. The following example illustrates this setting.  

\paragraph*{Styrene reactor} In an industrial styrene reactor~\cite{styrene}, the entries of $\x\in\Rn^8$ represent operating variables such as feed temperature, ethylbenzene flow rate, and steam pressure. Environmental variables, such as ambient temperature, catalyst age, and impurity profile, are collected in $\a$. The reactor yield $y$ may also vary because of catalyst fouling and sensor noise. To maximize the expected yield, we use the loss $R(y)=-y$. A simulator can be used to obtain repeated samples of $(\a,y)$. 

Evaluating the system or its simulator can be expensive, and our goal is to solve \eqref{prob} using these evaluations efficiently. We analyze the number of iterations required to obtain $\EE\|\nabla f(\hat{\x})\|\leq\epsilon$ under the stated surrogate-gradient assumptions and assess simulator-evaluation efficiency in the experiments.

\paragraph*{Elliptic PDE inverse problem}
We also consider the estimation of a spatially varying conductivity field
from a finite number of measurements. Here, $\x\in\Rn^{100}$ contains
the coefficients of the log-conductivity field, and the forward simulator
$G:\Rn^{100}\rightarrow\Rn^7$ returns seven measurements of the PDE
solution at prescribed boundary locations. The observed data
$\y_{\mathrm{obs}}$ contain Gaussian measurement noise generated once
before optimization. With observation-noise standard deviation $\sigma_{\mathrm{obs}}$,
the data-fitting loss is
$R(\y)=\frac{1}{2\sigma_{\mathrm{obs}}^2}\|\y-\y_{\mathrm{obs}}\|_2^2$.
Including quadratic regularization gives
\begin{equation*}
    F(\x)=R(G(\x))+\frac{1}{2}\|\x\|_2^2.
\end{equation*}
This is a deterministic special case of~\eqref{prob}: the simulator
output can be augmented as $\widetilde{\y}=(G(\x),\x)$, with loss
$\widetilde R(\y,\x)=R(\y)+\frac{1}{2}\|\x\|_2^2$ and a fixed
environment. Since the observations remain fixed, repeated evaluations
at the same $\x$ return the same objective value. Nevertheless, each
evaluation requires a forward PDE solve. Section~\ref{subsec:elliptic-pde}
describes the governing equation, discretization, and numerical results.

\subsection{Background on Surrogate-Based Minimization}
We review the local generative surrogate approach to solving \eqref{prob} proposed in~\cite{basepaper}. The key idea is to replace direct sampling from $p(\cdot \mid \a,\x)$ with a differentiable surrogate $\bar{\y}=S_\theta(\z,\a,\x)$, where $\z \sim p_{\z}$ is an auxiliary noise variable. The surrogate is trained so that, for a given $\a$ and $\x$, the distribution of $\bar{\y}$ approximates the black-box output distribution $p(\cdot \mid \a,\x)$. Thus, the surrogate induces the approximate objective
\begin{align}
    f_{\theta}(\x) := \EE_{\a \sim q}\EE_{\z \sim p_\z} \left[R(S_\theta(\z,\a,\x))\right].
\end{align}
Of particular interest are deep generative surrogates that are differentiable with respect to $\x$. They yield a Monte Carlo gradient estimate
\begin{align}
\nabla f(\x) \approx \nabla f_\theta(\x) \approx \frac{1}{K}\sum_{k=1}^K \nabla_{\x} R(S_\theta(\z_k, \a_k, \x))
\end{align}
that can be used within a stochastic gradient-based optimizer such as SGD. 

The approach described in \cite{basepaper} constructs training data by evaluating the black-box system at sampled parameter values and random environment values. Specifically, given $N$ candidate parameter values $\{\x_i\}_{i=1}^N$, we construct the dataset
\begin{align}
    \cD = \{(\x_i,\a_{ij},\y_{ij}) \mid \y_{ij}\sim p(\cdot\mid \x_i,\a_{ij}), \a_{ij}\sim q\},
\end{align}
with $1\leq i\leq N$ and $1\leq j\leq M$. Thus, each $\x_i$ is evaluated under $M$ sampled environments, requiring $NM$ simulator calls in total. A surrogate may then be trained on these samples so that $S_\theta(\z,\a_{ij},\x_i)$ reproduces the conditional distribution of $\y_{ij}$ given $(\a_{ij},\x_i)$, and subsequently used to estimate the gradients via backpropagation. Since learning a global surrogate can be impractical in high-dimensional parameter spaces, \cite{basepaper} instead trains a local model around the current iterate. After each update, nearby parameter values are sampled, the local surrogate is retrained, and the resulting gradient estimate is used in the next optimization step. Our first modification is to restrict this local training and the resulting gradient estimation to a randomly sampled low-dimensional subspace.

\subsection{Surrogate-Based Subspace Gradient Estimate}\label{ss:algo-expanded}  
The proposed algorithm targets the key challenge encountered in \cite{basepaper}, namely that of learning a $d$-dimensional local surrogate at every iteration. When $d$ is large, even a local surrogate may require many simulator calls, since training samples must sufficiently cover the entire neighborhood of the current iterate. The proposed method addresses this difficulty by replacing the full-dimensional local model with a sequence of low-dimensional local models. Specifically, at iteration $t$, the algorithm samples an $\ell$-dimensional orthonormal subspace basis $\P_t \in \Rn^{d \times \ell}$ uniformly at random, with $\ell \leq d$, so that 
\begin{align}\label{Pt}
	\P_t^\T\P_t &= \I_\ell & \EE[\P_t\P_t^\T] &= \frac{\ell}{d}\I_d.
\end{align}
Instead of exploring the full $d$-dimensional neighborhood of $\x_t$, the algorithm restricts attention to an affine space $\x_t + \cR(\P_t) := \{\x_t + \P_t \u: \u \in \Rn^\ell\}$. 

This construction is motivated by the cost of learning a local surrogate in high dimensions. A full local surrogate must approximate the conditional black-box output distribution as $\x$ varies along all $d$ directions around $\x_t$. In contrast, by fixing a random subspace and varying only $\u\in\Rn^\ell$, the proposed algorithm only needs to learn the local behavior of the simulator along $\ell$ directions. Thus, each surrogate-training problem has fewer parameter coordinates, with the aim of reducing the number of local samples needed for training. Across iterations, the subspace is resampled, so the method explores different low-dimensional slices of the ambient parameter space.

At iteration $t$ and for a given $\P_t$, let the reduced objective be given by 
\begin{align}
    \phi_t(\u)  := f(\x_t + \P_t\u)
\end{align}
whose gradient at $\u = \zero$ is given by $\nabla \phi_t(\zero) = \P_t^\T\nabla f(\x_t)$, which is the component of the full gradient expressed in the low-dimensional coordinates of the sampled subspace. Therefore, if we can estimate $\nabla \phi_t(\zero)$, we obtain a descent direction $\P_t\nabla \phi_t(\zero) = \P_t\P_t^\T\nabla f(\x_t)$, which is the projection of the full gradient onto the sampled subspace. 

We train a surrogate in the reduced coordinates to approximate the black-box output distribution along this local subspace. Specifically, we sample the perturbations 
\begin{align}
    \u_i &\in \cB_\ell(\zero, \varepsilon) & i = 1, \ldots, N
\end{align}
to form the candidate decision vectors $\x_{t}^i = \x_t + \P_t\u_i$ for $i = 1, \ldots, N$. For each candidate $\x_t^i$, the black-box system is evaluated under $M$ independently sampled environments $\a_{ij}\sim q$, yielding $\y_{ij} \sim p(\cdot \mid \x_t^i, \a_{ij})$ for $j = 1, \ldots, M$. The resulting samples $(\u_i, \a_{ij}, \y_{ij})$ are then used to train the surrogate $S_{\theta_t}(\z,\a,\u) \approx \y \sim p(\cdot\mid \x_t  + \P_t \u, \a)$. Equivalently, $S_{\theta_t}$ approximates the simulator output along the sampled subspace. 

Once trained, the surrogate induces the reduced surrogate objective 
\begin{align}
\phi_{\theta_t}(\u)
:=
\EE_{\a\sim q}
\EE_{\z\sim p_{\z}}
\left[
R(S_{\theta_t}(\z,\a,\u))
\right],
\end{align}
with the corresponding reduced gradient estimate
\begin{align}
\bar{\g}_t :=
\frac{1}{K}
\sum_{k=1}^K
\nabla_{\u}
R\left(S_{\theta_t}(\z_k,\a_k,\u)\right)\Big|_{\u=\zero},
\end{align}
where $\a_k\sim q$ and $\z_k\sim p_\z$. The full-space subspace direction is then obtained by lifting and scaling this reduced gradient
\begin{align}\label{gradest}
\g_t =\alpha\P_t\bar{\g}_t,
\end{align}
where $\alpha:=d/\ell$. The gradient estimate in \eqref{gradest} may now be used in the subspace SGD updates $\x_{t+1} = \x_t - \eta_t \g_t$. We denote this estimate by $\g_t$ rather than $\nabla f(\x_t, \xi_t)$, because it is a surrogate-based subspace gradient whose randomness includes the gradient-evaluation samples, sampled subspace, and surrogate-training procedure. If the surrogate gradient matches the exact reduced gradient, we simply have $\mathbf g_t = \frac{d}{\ell} \P_t\P_t^\T \nabla f(\x_t)$ and $\EE[\g_t \mid \x_t] = \nabla f(\x_t)$. Thus, $\g_t$ is a scaled projection of the full gradient onto the sampled subspace. The scaling factor $d/\ell$ compensates for the fact that only an $\ell$-dimensional component of the gradient is observed at iteration $t$. The gradient estimation algorithm is summarized in Algorithm~\ref{alg:single}.

\begin{algorithm}[t]
	\caption{Surrogate-based subspace gradient $\g_t$}
	\label{alg:single}
	\begin{algorithmic}[1]
		\Require $\x_t$
		\Parameters $\ell$, $(N,M,K,\varepsilon)$
		\State Draw $\P_t\in\Rn^{d\times\ell}$ satisfying \eqref{Pt}
		\State Initialize $\cD_t\gets\varnothing$
		\State Sample $\{\u_i\}_{i=1}^N\subset
		\cB_\ell(\zero,\varepsilon)$
		\For{$i=1$ \textbf{to} $N$}
		\State $\x_t^i\gets\x_t+\P_t\u_i$
		\For{$j=1$ \textbf{to} $M$}
		\State Sample $\a_{ij}\sim q$
		\State Sample
		$\y_{ij}\sim p(\cdot\mid\x_t^i,\a_{ij})$
		\State $\cD_t\gets\cD_t\cup
		\{(\u_i,\a_{ij},\y_{ij})\}$
		\EndFor
		\EndFor
		\State Train surrogate
		$S_{\theta_t}(\z,\a,\u)$ on $\cD_t$
		\State Draw mini-batch
		$\{(\z_k,\a_k)\}_{k=1}^K$
		\State Calculate $\g_t$ as in \eqref{gradest}
		\State \Return $\g_t$
	\end{algorithmic}
\end{algorithm}

\subsection{Surrogate-Based Subspace Gradient Pair Estimate}\label{sec:paired-surrogate}
To reduce the error in successive search directions, we consider the STORM recursion
\begin{subequations}\label{stormrec}
	\begin{align}
		\d_t &= \g_t + (1-a_t)(\d_{t-1}-\g_{t-1\mid t}) \\
		\x_{t+1} &= \x_t - \eta_t \d_t
	\end{align}
\end{subequations}
where $\eta_t$ and $a_t$ are step-size and momentum parameters, respectively, and $\g_{t-1\mid t}$ is an estimate of $\nabla f(\x_{t-1})$ computed using the same randomness as $\g_t$. The initial direction $\d_1$ can be chosen according to the STORM or AdaSTORM initialization. In the surrogate setting, both $\g_t$ and $\g_{t-1\mid t}$ must therefore be obtained from the same locally trained surrogate. An additional complication in the subspace setting is that the affine space $\x_t + \cR(\P_t)$ does not, in general, contain the sampled neighborhood of $\x_{t-1}$ needed for training. To address this, we need to train the surrogate on an enlarged local space that contains the two affine spaces $\x_t+\cR(\P_t)$ and $\x_{t-1}+\cR(\P_t)$. We therefore construct the smallest affine space containing both, given by 
\begin{align}
	\cA_t :=&\mathrm{aff}((\x_t +\cR(\P_t)) \cup (\x_{t-1} +\cR(\P_t))) \\
	& = \x_t +\cR(\P_t) + \mathrm{span}(\x_{t-1}-\x_t) \\
	&=\x_t + \cR(\Q_t) \label{Qt}
\end{align}
where $\Q_t$ contains $m_t \leq \min\{d,\ell+1\}$ orthonormal columns, obtained by augmenting $\P_t$ with the component of $\x_{t-1}-\x_t$ that is orthogonal to $\cR(\P_t)$. We can now write $\cA_t = \{\x_t + \Q_t\v : \v \in \Rn^{m_t}\}$ so that the two anchors $\x_t$ and $\x_{t-1}$ correspond to coordinates $\v = \zero$ and $\v = \Q_t^\T(\x_{t-1}-\x_t)$, respectively. 

%At the initialization, we can compute the estimate $\g_1$ as in \eqref{gradest} using Algorithm \ref{alg:single}. 
To estimate the pair at iteration $t>1$, we sample the perturbations $\u_i^t,\u_i^{t-1} \in \cB_\ell(\zero,\varepsilon)$ and form candidate decision vectors $\x_t^i = \x_t + \P_t\u_i^t$ and $\x_{t-1}^i = \x_{t-1} + \P_t\u_i^{t-1}$. Observe that all the candidate points lie in $\cA_t$ with common coordinates $\v_i^s = \Q_t^\T(\x_s - \x_t + \P_t\u_i^s)$. As before, for each candidate $\x_s^i$ with $s \in \{t, t-1\}$, we draw $M$ environmental samples $\a_{ij}^s \sim q$ and obtain $\y_{ij}^s \sim p(\cdot \mid \x_s^i, \a_{ij}^s)$. Subsequently, we use the dataset
\begin{align*}
	\cD_t &=\bigl\{(\v_i^{s},\a_{ij}^{s},\y_{ij}^{s}) \\
	&\hspace{1cm}: s\in \{t,t-1\}, 1\leq i \leq N, 1\leq j \leq M\bigr\}
\end{align*}
to train the surrogate $S_{\theta_t}(\z,\a,\v)$. After training, we draw a fresh mini-batch  $\{(\z_k,\a_k)\}_{k=1}^K$, with $\z_k\sim p_{\z}$ and $\a_k\sim q$, and compute the reduced gradient estimates along $\P_t$ as
\begin{align}\label{red-grad}
	\bar{\g}_t &= \frac{1}{K}\sum_{k=1}^K \nabla_{\u} R\left(S_{\theta_t}\left(\z_k,\a_k,\Q_t^\T\P_t\u\right)\right)\Big|_{\u=\zero},\\
	\bar{\g}_{t-1\mid t} &= \frac{1}{K}\sum_{k=1}^K \nabla_{\u} R\Bigl(S_{\theta_t}\Bigl(\z_k,\a_k,\nonumber\\
    &\qquad\Q_t^\T(\x_{t-1}-\x_t+\P_t\u)\Bigr)\Bigr)\Big|_{\u=\zero}.
\end{align}
The full-space estimates are given by
\begin{align}\label{pairgt}
	\g_t&=\frac{d}{\ell}\P_t\bar{\g}_t, &
	\g_{t-1\mid t}
	&=\frac{d}{\ell}\P_t\bar{\g}_{t-1\mid t}.
\end{align}
Thus, $\g_t$ and $\g_{t-1\mid t}$ are estimates of $\nabla f(\x_t)$ and $\nabla f(\x_{t-1})$, respectively, obtained using the same surrogate, subspace, and gradient-evaluation mini-batch, and hence can be used within the STORM recursion.

The construction above does not require the perturbations at the two anchors to be sampled independently. In our implementation, we set $\u_i^t=\u_i^{t-1}=\u_i$, so that the two neighborhoods have identical sampling geometry relative to their respective anchors. We additionally use $\a_{ij}^t=\a_{ij}^{t-1}=\a_{ij}$, so that corresponding candidate points are evaluated under the same external environment. This couples the environmental samples used to learn the change in simulator behavior between the two anchors. These choices are not required by the convergence analysis, but can improve the quality of the learned gradient difference $\g_t-\g_{t-1\mid t}$ in some cases. The paired surrogate-based subspace gradient estimation algorithm is summarized in Algorithm \ref{alg:paired}.
\begin{algorithm}[t]
	\caption{Surrogate-based subspace gradient pair $(\g_t,\g_{t-1\mid t})$}
	\label{alg:paired}
	\begin{algorithmic}[1]
		\Require $\x_t$ and $\x_{t-1}$ for $t > 1$
		\Parameters $\ell$, $(N,M,K,\varepsilon)$
		\State Draw $\P_t\in\Rn^{d\times\ell}$ satisfying \eqref{Pt}
		\State Construct orthonormal basis $\Q_t \in \Rn^{d \times m_t}$ satisfying \eqref{Qt}
		\State Initialize $\cD_t\gets\varnothing$
		\State Sample $\{\u_i\}_{i=1}^N\subset
		\cB_\ell(\zero,\varepsilon)$
		\For{$i=1$ \textbf{to} $N$}
		\For{$j=1$ \textbf{to} $M$}
		\State Sample $\a_{ij}\sim q$
		\For{$s\in \{t,t-1\}$}
		\State $\x_s^i\gets\x_s+\P_t\u_i$
		\State Sample
		$\y_{ij}^{s}\sim
		p(\cdot\mid\x_s^i,\a_{ij})$
		\State $\displaystyle
		\v_i^{s}\gets
		\Q_t^\T(\x_s-\x_t+\P_t\u_i)$
		\State $\displaystyle
		\cD_t\gets\cD_t\cup
		\{(\v_i^{s},\a_{ij},\y_{ij}^{s})\}$
		\EndFor
		\EndFor
		\EndFor
		\State Train surrogate
		$S_{\theta_t}(\z,\a,\v)$ on $\cD_t$
		\State Draw mini-batch
		$\{(\z_k,\a_k)\}_{k=1}^K$,
		\State Calculate $\g_t$ and $\g_{t-1 \mid t}$ as in \eqref{pairgt}
		\State \Return $\g_t$, $\g_{t-1\mid t}$
	\end{algorithmic}
\end{algorithm}

\subsection{\textsc{SSD-STORM} and \textsc{SSD-AdaSTORM}}
Finally, the paired surrogate estimates can be used within the STORM recursion in \eqref{stormrec}. We consider two choices for the initialization, momentum, and step-size parameters. The first follows the original STORM parameter schedule \cite{Cutkosky2019_NIPS}:
\begin{align}\label{para-storm}
	a_t &= c\eta_{t-1}^2, &\eta_t &= k\big(w+\sum_{i=1}^{t}\norm{\g_i}^2\big)^{-1/3}
\end{align}
for $t>1$, with $\d_1=\P_1\gb_1=\g_1/\alpha$ and $\eta_1=k(w+\norm{\g_1}^2)^{-1/3}$. The constants $(k,w,c)$ are selected according to the convergence conditions specified later. We refer to this algorithm as SSD-STORM.

While the STORM schedule achieves the desired stochastic first-order rate, its parameters $(k,w,c)$ generally depend on problem-dependent quantities. The AdaSTORM schedule in~\cite{AdaSTORM} achieves the same stochastic rate without requiring these problem-dependent constants. Specifically, for a prescribed horizon $T \geq \max\{2,\lceil \alpha \rceil\}$ and some $\rho \in (0,1/3)$, we set, for all $t\geq1$,
\begin{subequations}\label{para-adastorm}
	\begin{align}
		b_T &:= (\alpha^2 T)^{1/3} \hspace{1cm} a_t = a = \alpha(2b_T)^{-2} \label{eq:adastorm-at}\\
		\eta_t &= \min\left\{b_T^{-1}, b_T^{-(1-\rho)} \Big(\sum_{i=1}^{t}\norm{\d_i}^2\Big)^{-\rho} \right\}. \label{eq:adastorm-etat}
	\end{align}
\end{subequations}
Thus, the AdaSTORM variant eliminates the three tuning parameters $(k,w,c)$ and instead requires only the exponent $\rho$ in addition to the horizon $T$. However, SSD-AdaSTORM, following \cite{AdaSTORM}, uses a larger initial batch: we obtain $B_0=\lceil b_T\rceil$ independent estimates $\{\g_1^{(b)}\}_{b=1}^{B_0}$ from Algorithm~\ref{alg:single} at $\x_1$ and set 
\begin{align}\label{ada-init}
	\d_1=\frac{1}{B_0}\sum_{b=1}^{B_0}\g_1^{(b)}.
\end{align}
Algorithm~\ref{alg:ssd-storm} summarizes both variants. For fixed $(N,M)$, Algorithm~\ref{alg:single} uses $NM$ simulator evaluations, whereas Algorithm~\ref{alg:paired} uses $2NM$. Thus, $T$ iterations require $NM[1+2(T-1)]$ evaluations for SSD-STORM and $NM[B_0+2(T-1)]$ for SSD-AdaSTORM. These counts describe the stated sampling routines; the convergence analysis does not specify how $(N,M,K)$ must scale to satisfy the surrogate-gradient assumptions.

\begin{algorithm}[t]
	\caption{\textsc{SSD-STORM} and \textsc{SSD-AdaSTORM}}
	\label{alg:ssd-storm}
	\begin{algorithmic}[1]
		\Require Initial iterate $\x_1$
		\Parameters $T$, $\ell$, $(N,M,K,\varepsilon)$
		\Parameters $(k,w,c)$ \textbf{or} $\rho$ 
		\State \textsc{SSD-STORM:} Obtain $\g_1$ from Alg. \ref{alg:single}, set $\d_1\gets\g_1/\alpha$
		\State \textsc{SSD-AdaSTORM: } Obtain $\{\g_1^{(b)}\}_{b=1}^{B_0}$ from Alg. \ref{alg:single}, set $\d_1$ as in \eqref{ada-init}. 
		\State Set $\eta_1$ as per \eqref{para-storm} or \eqref{para-adastorm}
		\State $\x_2\gets\x_1-\eta_1\d_1$
		\For{$t=2$ \textbf{to} $T$}
			\State Obtain $(\g_t,\g_{t-1\mid t})$ from Algorithm~\ref{alg:paired} at $(\x_t,\x_{t-1})$
			\State Obtain $a_t$ as per \eqref{para-storm} or \eqref{para-adastorm}
			\State $\d_t\gets \g_t+(1-a_t)(\d_{t-1}-\g_{t-1\mid t})$
			\State Obtain $\eta_t$ as per \eqref{para-storm} or \eqref{para-adastorm}
			\State $\x_{t+1}\gets\x_t-\eta_t\d_t$
		\EndFor
		\State Select $\hat{\x}$ uniformly from $\{\x_1,\ldots,\x_T\}$
		\State \Return $\hat{\x}$
	\end{algorithmic}
\end{algorithm}

\section{Performance Analysis}\label{sec:convergence}
This section establishes iteration-complexity bounds for SSD-STORM and SSD-AdaSTORM. We first state the common assumptions and derive moment and tracking bounds. We then specialize the analysis to the two parameter schedules. 

\subsection{Assumptions} \label{sec:assum}
Let $\mathcal F_{t-1}$ denote the history available at the start of iteration $t$. Thus, conditioned on $\mathcal F_{t-1}$, the quantities $\x_t$, $\x_{t-1}$, $\d_{t-1}$, and $\eta_{t-1}$ are fixed, whereas the subspace, simulator samples, surrogate-training randomness, and gradient-evaluation samples used at iteration $t$ are random. The subspace is sampled independently of $\mathcal F_{t-1}$. We use the abbreviated notation $\EE_t[\cdot] :=\EE[\cdot\mid\mathcal F_{t-1}]$ to denote the expectation over these random quantities generated at iteration $t$.

We begin with the standard smoothness assumption. 

\begin{assumption}\label{as-smooth}
	The objective function $f$ is bounded below by $f^\star > -\infty$  and is $L_f$-smooth.
\end{assumption}

Next, we remark that the bounded-variance condition used for the full stochastic gradient in \cite{Cutkosky2019_NIPS} does not directly describe the lifted
subspace estimate $\g_t$. Indeed, even when the reduced gradient is exact, i.e., $\gb_t=\P_t^\T\nabla f(\x_t)$, random-subspace sampling gives
$\EEt{\norm{\g_t-\nabla f(\x_t)}^2}	=(\alpha-1)\norm{\nabla f(\x_t)}^2$, which is nonzero for $\alpha > 1$. Instead, we need to impose accuracy conditions on the individual directional derivatives learned by the surrogate and account for the projection error separately. 

\begin{assumption}\label{as-var}
	The reduced estimates in \eqref{red-grad} satisfy:
	\begin{align}
		\EE[\gb_t\mid\cF_{t-1},\P_t] &=\P_t^\T\nabla f(\x_t), \label{gbt-unbiased}\\
		\EE[\gb_{t-1\mid t}\mid\cF_{t-1},\P_t] &=\P_t^\T\nabla f(\x_{t-1}). \label{gbt1-unbiased}
	\end{align}
	Moreover, for each $j=1,\ldots,\ell$, we have:
	\begin{align}
		\Et{\left|[\gb_t-\P_t^\T\nabla f(\x_t)]_j\right|^2} &\leq\frac{\sigma^2}{d},\label{gbt-var}\\
		\Et{\left|[\gb_{t-1\mid t}-\P_t^\T\nabla f(\x_{t-1})]_j	\right|^2}	&\leq\frac{\sigma^2}{d}, \label{gbt1-var}\\
		\Et{\left|[\gb_t-\gb_{t-1\mid t}]_j\right|^2}&\leq\frac{L_g^2}{d}\norm{\x_t-\x_{t-1}}^2.\label{gbt-diff}
	\end{align}
	Conditions involving $\gb_{t-1\mid t}$ hold for $t\geq2$, while the remaining conditions hold for $t\geq1$. 
\end{assumption}
The normalization by $d$ bounds the variance per estimated direction, with $\sigma^2$ representing the aggregate variance budget over $d$ directions. To interpret Assumption~\ref{as-var}, consider an unbiased stochastic gradient $\nabla f(\x,\xi)$ with variance bounded by $\sigma^2$. Let $\p_{t,j}$ denote the $j$-th column of $\P_t$, and consider uniformly oriented orthonormal directions satisfying $\Et{\p_{t,j}\p_{t,j}^\T}=\I_d/d$. If $\xi_t$ is sampled independently of $\P_t$ and the history, then \eqref{gbt-unbiased}--\eqref{gbt1-var} hold for $\gb_t=\P_t^\T\nabla f(\x_t,\xi_t)$ and $\gb_{t-1\mid t}=\P_t^\T\nabla f(\x_{t-1},\xi_t)$. For example, 
\begin{align}
	&\Et{\left|[\gb_t-\P_t^\T\nabla f(\x_t)]_j\right|^2} \nonumber\\
	&= \Et{\left|\p_{t,j}^\T	\bigl(\nabla f(\x_t,\xi_t)-\nabla f(\x_t)\bigr) \right|^2}\leq\frac{\sigma^2}{d}.
\end{align}
Condition~\eqref{gbt-diff} also follows if the stochastic gradient is mean-square Lipschitz with parameter $L_g$. Related coordinate-wise or block-wise bounds appear in stochastic coordinate-descent analyses; see, e.g.,~\cite{dang2015stochastic}. In our setting, the reduced gradients are learned from finitely many simulator observations. Assumption~\ref{as-var} specifies the properties required of these estimates; the surrogate-training procedure alone does not establish exact conditional unbiasedness or the stated moment bounds. The convergence guarantees are conditional on these properties. As in~\cite{basepaper}, the practical surrogate gradients approximate the objective gradients. Appendix~\ref{app:oracle-assessment} examines their empirical bias and mean-square behavior. These finite-sample experiments motivate the assumptions but do not verify them for all iterates.

\subsection{Preliminary Results}
An immediate implication of Assumption \ref{as-var} and the form of $\P_t$ in \eqref{Pt} is the following set of bounds on the lifted estimates $\g_t$ and $\g_{t-1\mid t}$. Recall that $\alpha = d/\ell$. 
\begin{lemma}\label{lem-var}
	Under Assumption~\ref{as-var} and the subspace construction~\eqref{Pt}, the lifted estimates $\g_t = \alpha \P_t\gb_t$ and $\g_{t-1\mid t} = \alpha \P_t \gb_{t-1\mid t}$ satisfy: 
	\begin{align}
		\Et{\g_t} = \nabla f(\x_t) ~~~&\Et{\g_{t-1\mid t}} = \nabla f(\x_{t-1})\label{gt-unbiased}\\
		\EEt{\norm{\g_t}^2} &\leq \alpha \norm{\nabla f(\x_t)}^2 + \alpha\sigma^2 \label{gt-norm}\\
		\EEt{\norm{\g_t - \nabla f(\x_t)}^2} &\leq (\alpha-1)\norm{\nabla f(\x_t)}^2 + \alpha\sigma^2 \label{gt-var}\\
		&\hspace{-2.9cm}\EEt{\norm{\g_{t-1\mid t} - \nabla f(\x_{t-1})}^2} \nonumber\\
		&\leq (\alpha-1)\norm{\nabla f(\x_{t-1})}^2 + \alpha\sigma^2 \label{gt1-var}\\
		&\hspace{-2.9cm}\EEt{\norm{\g_t - \g_{t-1\mid t} - (\nabla f(\x_t) - \nabla f(\x_{t-1}))}^2} \nonumber \\
		&\leq \alpha L_g^2\norm{\x_t - \x_{t-1}}^2 \label{gt-diff}
	\end{align}
\end{lemma}

\begin{IEEEproof}
	For unbiasedness, we have 
	\begin{align}
		\Et{\g_t} &= \alpha\Et{\P_t\EE[\gb_t\mid \cF_{t-1}, \P_t]} \\
		&\eqtext{\eqref{gbt-unbiased}} \alpha \Et{\P_t\P_t^\T}\nabla f(\x_t) \eqtext{\eqref{Pt}} \nabla f(\x_t).
	\end{align}
	The unbiasedness of $\g_{t-1\mid t}$ follows similarly from \eqref{gbt1-unbiased}.  
		
	Next, for brevity, let us denote $\r_t = \gb_t - \P_t^\T\nabla f(\x_t)$. Then, we have the decomposition
	\begin{align}
		\g_t - \nabla f(\x_t)  = (\alpha \P_t\P_t^\T - \I_d) \nabla f(\x_t) + \alpha \P_t\r_t
	\end{align}
	where repeated application of \eqref{Pt} gives
	\begin{align}
		&\EEt{\norm{(\alpha\P_t\P_t^\T - \I)\nabla f(\x_t)}^2}\nonumber\\
		& = \nabla f(\x_t)^\T[(\alpha^2-2\alpha)\Et{\P_t\P_t^\T} + \I]\nabla f(\x_t) \\
		& = (\alpha-1)\norm{\nabla f(\x_t)}^2.\label{lem1-decomp}
	\end{align}
	Since $\norm{\P_t\r_t} = \norm{\r_t}$, we can write
	\begin{align}\label{lem1-decomp2}
		\EEt{\norm{\g_t - \nabla f(\x_t)}^2}&\leqtext{\eqref{lem1-decomp}} (\alpha-1)\norm{\nabla f(\x_t)}^2 + \alpha^2 \EEt{\norm{\r_t}^2}
	\end{align}
	where the cross term vanishes since $\EE[\r_t \mid \cF_{t-1}, \P_t] = 0$.  Summing the coordinate-wise bounds in Assumption \ref{as-var} over $1\leq j \leq \ell$, we obtain $\EEt{\norm{\r_t}^2} \leq \frac{\sigma^2}{\alpha}$, which, upon substitution into \eqref{lem1-decomp2}, yields \eqref{gt-var}. The bound in \eqref{gt1-var} can likewise be obtained from \eqref{gbt1-unbiased} and \eqref{gbt1-var}. The second-moment bound follows from 
	\begin{align}
		\EEt{\norm{\g_t}^2} &= \EEt{\norm{\g_t - \nabla f(\x_t)}^2} + \norm{\nabla f(\x_t)}^2 \\
		&\leqtext{\eqref{gt-var}} \alpha \norm{\nabla f(\x_t)}^2 + \alpha\sigma^2
	\end{align}
	which is the required result in \eqref{gt-norm}. Finally, from \eqref{gt-unbiased}, we obtain
	\begin{align}
		&\EEt{\norm{\g_t - \g_{t-1\mid t} - (\nabla f(\x_t) - \nabla f(\x_{t-1}))}^2} \\
		&\leq \EEt{\norm{\g_t - \g_{t-1\mid t}}^2} \\
		& \eqtext{\eqref{Pt}} \alpha^2\EEt{\norm{\gb_t - \gb_{t-1 \mid t}}^2} \leqtext{\eqref{gbt-diff}} \alpha L_g^2\norm{\x_t - \x_{t-1}}^2
	\end{align}
	where the last inequality follows from summing \eqref{gbt-diff} over $1\leq j \leq \ell$. 
\end{IEEEproof}

Henceforth, Assumption~\ref{as-var} enters the analysis only through the moment bounds established in Lemma~\ref{lem-var}. For the sake of brevity, define the tracking error vector
\begin{align}
	\e_t:=\d_t-\nabla f(\x_t). \label{eq:tracking-error}
\end{align}
As in \cite[Lemma 2]{Cutkosky2019_NIPS}, we can write $\e_t  = (1-a_t)\e_{t-1} + \w_t$, where 
\begin{align}\label{wt}
	&\w_t := a_t(\g_t-\nabla f(\x_t)) \nonumber\\
	&+(1-a_t) \left[\g_t-\g_{t-1\mid t} -\bigl(\nabla f(\x_t)-\nabla f(\x_{t-1})\bigr)\right].
\end{align}
Taking squared norm and expanding, we obtain 
\begin{align}
	\EEt{\norm{\e_t}^2} = (1-a_t)^2\norm{\e_{t-1}}^2 + \EEt{\norm{\w_t}^2}\label{lem-track-etnorm}
\end{align}
where the cross-term vanishes since $\Et{\w_t} = 0$ from \eqref{gt-unbiased}. For the subsequent analysis, we will denote $L = \max\{L_f,L_g\}$. For both algorithms, we use the descent inequality obtained from the $L$-smoothness of $f$: 
\begin{align}
	&f(\x_{t+1}) - f(\x_t) \leq -\eta_t\langle\nabla f(\x_t),\d_t\rangle + \frac{\eta_t^2L}{2}\norm{\d_t}^2\\
	&=-\frac{\eta_t}{2}\norm{\nabla f(\x_t)}^2 + \frac{\eta_t}{2}\norm{\e_t}^2 - \frac{\eta_t}{2}(1-\eta_tL)\norm{\d_t}^2. \label{descent}
\end{align}
Inequality~\eqref{descent} follows the argument in~\cite[Lemma~1]{Cutkosky2019_NIPS}, with the final negative term retained. The preceding bounds apply to both SSD-STORM and SSD-AdaSTORM. We next analyze SSD-STORM. 

\subsection{Performance of SSD-STORM}
The analysis of SSD-STORM requires an additional assumption, which is the counterpart of the $G$-Lipschitz assumption in \cite{Cutkosky2019_NIPS}.
\begin{assumption}\label{as-G}
	There exists a deterministic $G$ such that 
	\begin{subequations}\label{eq-G}
		\begin{align}
		\norm{\gb_t} &\leq G  & \text{almost surely} \\
		\Et{[\gb_t]_j^2} & \leq \frac{G^2}{d} & 1\leq j \leq \ell
	\end{align}
	\end{subequations}
\end{assumption}
The realization-wise bound in Assumption \ref{as-G} can follow from bounded surrogate Jacobians and loss derivatives over the local training region. The mean-square bound on each element of $\gb_t$ is applicable if each component of the gradient estimate is bounded on average by the same quantity, irrespective of $\ell$. This assumption is specific to the SSD-STORM parameter schedule and will not be required for the SSD-AdaSTORM analysis. Under Assumption \ref{as-G}, we observe that $\norm{\g_t}^2 \leq \alpha^2G^2$ almost surely and $\EEt{\norm{\g_t}^2} \leq \alpha G^2$, which can be viewed as counterparts of the bounded stochastic gradient assumption used in \cite{Cutkosky2019_NIPS}. Since $\alpha \geq 1$, the per-realization bound on the gradient estimate is greater than or equal to the mean-square bound. 

Next, we provide a tracking lemma for SSD-STORM that follows from applying the adaptive stepsizes in \eqref{para-storm} to \eqref{lem-track-etnorm}. While a similar result appears in the proof of \cite[Theorem~1]{Cutkosky2019_NIPS}, directly applying it here requires us to use the almost sure bound $\norm{\g_t}^2\leq\alpha^2G^2$, which ultimately leads to an additional factor of $\alpha$ in the complexity results. The following lemma instead utilizes the mean-square bound $\EEt{\norm{\g_t}^2}\leq\alpha G^2$ for the history-dependent part of the tracking error while using the almost sure bound only for the terms generated in the current iteration. 

\begin{lemma}\label{lem-track-storm}
	Under Assumptions \ref{as-smooth}--\ref{as-G} and for parameters
		\begin{align}
		k&=\frac{G^{2/3}}{\alpha^{1/3}L}, & c&=16\alpha L^2, & w&=64\alpha^2G^2, \label{eq-storm-kcw}
	\end{align}
 	it holds for every $t\geq 2$:
 	\begin{align}\label{eq-track-storm}
 		\EE\big[\tfrac{{\norm{\e_t}^2}}{\eta_t}\big] &\leq \EE\Big[(1-16\alpha L^2\eta_{t-1}^2)\tfrac{\norm{\e_{t-1}}^2}{\eta_{t-1}}\nonumber\\
 		&+ 4c^2\eta_{t-1}^3\EE_t\norm{\g_t}^2 + 4\alpha L^2\eta_{t-1}\norm{\d_{t-1}}^2\Big].
 	\end{align}
\end{lemma}

\begin{IEEEproof}
	First note that the parameter choices satisfy the required conditions on $\eta_t$ and $a_t$. Specifically,
	\begin{align}
		\eta_t &\leq \eta_0 = \frac{k}{w^{1/3}} = \frac{1}{4\alpha L} \leq \frac{1}{4L} \label{etat-condition}\\
		a_t &= c\eta_{t-1}^2 \leq \frac{1}{\alpha} \leq 1 \label{at-condition}
	\end{align}
	We begin by expanding the left-hand side of \eqref{eq-track-storm} as
	\begin{align}
		&\Etb{\tfrac{{\norm{\e_t}^2}}{\eta_t}} = \Etb{\left(\tfrac{1}{\eta_t}-\tfrac{1}{\eta_{t-1}}\right)\norm{\e_t}^2} + \tfrac{1}{\eta_{t-1}}\EE_t{\norm{\e_t}^2} \label{lem-track-ineq1}\\
		&\leqtext{\eqref{lem-track-etnorm}}\Etb{\left(\tfrac{1}{\eta_t}-\tfrac{1}{\eta_{t-1}}\right)\norm{\e_t}^2} + \tfrac{(1-a_t)^2}{\eta_{t-1}}\norm{\e_{t-1}}^2 + \tfrac{\EEt{\norm{\w_t}^2}}{\eta_{t-1}}.\nonumber
	\end{align}
	Consider the first term on the right of \eqref{lem-track-ineq1}. Departing from \cite[Lemma 2]{Cutkosky2019_NIPS}, we use the concavity of $x^{1/3}$ to obtain
	\begin{align}
		\frac{1}{\eta_t}-\frac{1}{\eta_{t-1}}\leq \frac{\norm{\g_t}^2}{3k(w+\sum_{i=1}^{t-1}\norm{\g_i}^2)^{2/3}} = \frac{\eta_{t-1}^2}{3k^3}\norm{\g_t}^2
	\end{align}
	so as to obtain
	\begin{align}
		&\Etb{\left(\tfrac{1}{\eta_t}-\tfrac{1}{\eta_{t-1}}\right)\norm{\e_t}^2} \leq \frac{\eta_{t-1}^2}{3k^3}\Et{\norm{\g_t}^2\norm{\e_t}^2}\\
		&\leq\frac{\eta_{t-1}^2}{3k^3}\left[2(1-a_t)^2\norm{\e_{t-1}}^2\Et{\norm{\g_t}^2} + 2\Et{\norm{\g_t}^2\norm{\w_t}^2}\right]\nonumber\\
		&\leqtext{\eqref{eq-G}}(1-a_t)^2\frac{2\eta_{t-1}^2\alpha G^2}{3k^3}\norm{\e_{t-1}}^2 + \frac{2\eta_{t-1}^2\alpha^2G^2}{3k^3}\EEt{\norm{\w_t}^2}.\nonumber
	\end{align}
	Here, we use the tighter mean-square bound in Assumption~\ref{as-G} for the first term and the almost-sure bound for the second term. Substituting into \eqref{lem-track-ineq1}, we obtain
	\begin{align}
		\Etb{\tfrac{{\norm{\e_t}^2}}{\eta_t}} &\leq (1-a_t)^2\left(1+\tfrac{2\eta_{t-1}^3\alpha G^2}{3k^3}\right)\tfrac{\norm{\e_{t-1}}^2}{\eta_{t-1}} \nonumber\\
		&+ \left(1+\tfrac{2\eta_{t-1}^3\alpha^2G^2}{3k^3}\right)\tfrac{\EEt{\norm{\w_t}^2}}{\eta_{t-1}}\label{lem-track-bnd}
	\end{align}
	It remains to apply the specified choice of parameters to obtain the required inequality. From \eqref{etat-condition}, we have that $\tfrac{2\eta_{t-1}^3\alpha G^2}{3k^3} = \tfrac{a_t}{24}(\eta_{t-1}\alpha L) \leq \frac{a_t}{96}$. Hence the coefficient of the first term in \eqref{lem-track-bnd} can be bounded as 
	\begin{align}
		&(1-a_t)^2\left(1+\tfrac{2\eta_{t-1}^3\alpha G^2}{3k^3}\right)  \nonumber\\
		&\leq (1-a_t)^2\left(1+\tfrac{a_t}{96}\right) \leq 1-a_t  = 1 - 16\alpha L^2\eta_{t-1}^2 \label{lem-track-final1}
	\end{align}
	On the other hand, the coefficient of the second term can simply be bounded as
	%\begin{align}
	%	\frac{2}{3}\alpha^3L^3\eta_{t-1}^3 = \frac{a_t}{24}\alpha^2L\eta_{t-1}
	%\end{align}
	\begin{align}
		1+\tfrac{2\eta_{t-1}^3\alpha^2G^2}{3k^3} = 1+\tfrac{2(\eta_{t-1}\alpha L)^3}{3} < 2
%		\tfrac{a_t\eta_{t-1}L}{24} < 2 
		\label{lem-track-final2}
	\end{align}
	Finally, the term $\EEt{\norm{\w_t}^2}$ can be bounded from Lemma \ref{lem-var} as
	\begin{align}
		&\EEt{\norm{\w_t}^2} \leq 2a_t^2\EEt{\norm{\g_t-\nabla f(\x_t)}^2}\\
		&+2(1-a_t)^2\EEt{\norm{\g_t-\g_{t-1\mid t} -\bigl(\nabla f(\x_t)-\nabla f(\x_{t-1})\bigr)}^2}  \nonumber\\
		&\leqtext{\eqref{gt-diff}} 2c^2\eta_{t-1}^4\EEt{\norm{\g_t}^2} + 2\alpha L^2\eta_{t-1}^2\norm{\d_{t-1}}^2. \label{lem-track-wt}
	\end{align}
	where we have also used $1-a_t\leq 1$ and $L_g\leq L$. Substituting \eqref{lem-track-final1}, \eqref{lem-track-final2}, and \eqref{lem-track-wt} into \eqref{lem-track-bnd}, we obtain
	\begin{align}
		\Etb{\tfrac{{\norm{\e_t}^2}}{\eta_t}} &\leq (1-16\alpha L^2\eta_{t-1}^2)\tfrac{\norm{\e_{t-1}}^2}{\eta_{t-1}} \nonumber\\
		&+4c^2\eta_{t-1}^3\EEt{\norm{\g_t}^2} + 4\alpha L^2\eta_{t-1}\norm{\d_{t-1}}^2\label{lem-track-bnd2}
	\end{align}
	Taking full expectation in \eqref{lem-track-bnd2} yields the required inequality. 
\end{IEEEproof}

We now state the convergence guarantee for SSD-STORM. 
\begin{theorem}\label{thm-storm}
	Under Assumptions~\ref{as-smooth}--\ref{as-G} and the parameter choices in \eqref{eq-storm-kcw}, Algorithm \ref{alg:ssd-storm} achieves the bound
	\begin{align}\label{eq-storm-rate}
		\EE\norm{\nabla f(\hat{\x})} &\leq 3(LM_T)^{3/4}\left(\tfrac{\alpha}{GT}\right)^{1/2} + 2\sqrt{LM_T}\left(\tfrac{\alpha \sigma}{GT}\right)^{1/3}.	\nonumber\\
		&=\Ot\left(\sqrt{\frac{\alpha}{T}}+\left(\frac{\alpha\sigma}{T}\right)^{1/3}\right).
	\end{align}
	where $M_T:= 	 4(f(\x_1)-f^\star) + \frac{G^2}{L}\left[1+128\log(T+1)\right] = \Ot(1)$.
\end{theorem}

\begin{IEEEproof}
	The proof follows the recursive-error and Lyapunov approach of \cite{Cutkosky2019_NIPS}, but uses the modified descent inequality \eqref{descent} and Lemma \ref{lem-track-storm}. We use $\eta_tL\leq\frac{1}{4}$ in \eqref{descent} to obtain
	\begin{align}
		f(\x_{t+1}) - f(\x_t)	&\leq -\frac{\eta_t}{2}\norm{\nabla f(\x_t)}^2 + \frac{\eta_t}{2}\norm{\e_t}^2 - \frac{3\eta_t}{8}\norm{\d_t}^2.\nonumber
	\end{align}
	Taking expectations and shifting the index to match Lemma~\ref{lem-track-storm}, we obtain
	\begin{align}
		&\EE[f(\x_t) - f(\x_{t-1})] \label{thm-storm-descent}\\
		&\leq \EE\left[-\tfrac{\eta_{t-1}}{2}\norm{\nabla f(\x_{t-1})}^2 + \tfrac{\eta_{t-1}}{2}\norm{\e_{t-1}}^2 - \tfrac{3\eta_{t-1}}{8}\norm{\d_{t-1}}^2\right]\nonumber
	\end{align}
	Dividing \eqref{eq-track-storm} by $c = 16\alpha L^2$ and adding it to \eqref{thm-storm-descent}, we get
	\begin{align}
		&\EE[f(\x_t) + \tfrac{\norm{\e_t}^2}{16\alpha L^2 \eta_t}]	- \EE[f(\x_{t-1}) + \tfrac{\norm{\e_{t-1}}^2}{16\alpha L^2 \eta_{t-1}}] \nonumber\\
		&\leq \EE\Big[-\tfrac{\eta_{t-1}}{2}\norm{\nabla f(\x_{t-1})}^2 + 4c\eta_{t-1}^3\norm{\g_t}^2  \nonumber\\
		&\hspace{1cm}- \tfrac{\eta_{t-1}}{2}\norm{\e_{t-1}}^2 - \tfrac{\eta_{t-1}}{8}\norm{\d_{t-1}}^2\Big]	
	\end{align}
	As in the proof of \cite[Theorem 1]{Cutkosky2019_NIPS}, defining the Lyapunov function $\Phi_t = f(\x_t) + \tfrac{\norm{\e_t}^2}{16\alpha L^2 \eta_t}$ and dropping the last two negative terms, we obtain the key inequality
	\begin{align}
		\EE[\Phi_t - \Phi_{t-1}] \leq \EE\left[-\tfrac{\eta_{t-1}}{2}\norm{\nabla f(\x_{t-1})}^2 + 4c\eta_{t-1}^3\norm{\g_t}^2 \right]\nonumber
	\end{align}
	Summing telescopically over $t = 2, \ldots, T$ and adding it to \eqref{thm-storm-descent} for $t = T+1$, we obtain
	\begin{align}
		2&\EE[f(\x_{T+1})  - f^\star] + \sum_{t=1}^T \EE[\eta_t \norm{\nabla f(\x_t)}^2] \nonumber\\
		&\leq 2\EE[\Phi_1-f^\star] + 8 c\sum_{t=2}^T\EE[\eta_{t-1}^3\norm{\g_t}^2]\nonumber\\
		& -\EE\left[2\left(\tfrac{1}{c\eta_T} -\tfrac{\eta_T}{2}\right)\norm{\e_T}^2 + \tfrac{3}{4}\eta_T\norm{\d_T}^2\right]\label{thm-storm-final}
	\end{align}
	Note that the last two terms are nonpositive since $c\eta_T^2 \leq 1$ and can be dropped. The first term on the right is initialization-dependent while the second term depends on the gradient approximation error. 
	
	Starting with $\d_1 = \g_1/\alpha$, we have
	\begin{align}
		\EE&\norm{\e_1}^2 = \EE\norm{\g_1/\alpha-\nabla f(\x_1)}^2 \\
		&= \tfrac{1}{\alpha^2}\EE\norm{\g_1-\nabla f(\x_1)}^2 + \left(1-\tfrac{1}{\alpha}\right)^2\norm{\nabla f(\x_1)}^2 \nonumber\\
		&\leq \tfrac{1}{\alpha^2}\EE\norm{\g_1}^2 + \norm{\nabla f(\x_1)}^2 \nonumber\\
		&\leqtext{\eqref{eq-G}} G^2 + \norm{\nabla f(\x_1)}^2 \leqtext{\ref{as-smooth}} G^2 + 2L(f(\x_1)-f^\star)
	\end{align}
	where we have also used $\alpha\geq 1$. Using $\frac{1}{\eta_1}\leq\frac{2}{\eta_0}=8\alpha L$ in the definition of $\Phi_1$ then gives
	\begin{align}
		\EE[\Phi_1-f^\star] \leq 2(f(\x_1)-f^\star) + \frac{G^2}{2 L}.
	\end{align}
	The biased initialization $\d_1=\g_1/\alpha$ therefore keeps this bound independent of $\alpha$. The unbiased initialization $\d_1=\g_1$ would introduce an additional factor depending on $\alpha$. 
	
	For the second term in \eqref{thm-storm-final}, we note that since $\norm{\g_t}^2\leq \alpha^2G^2$ and $w \geq 2\alpha^2 G^2$, we can use the logarithmic-sum argument used in the proof of \cite[Theorem 1]{Cutkosky2019_NIPS} to obtain 
	\begin{align}
		\sum_{t=2}^T\EE[\eta_{t-1}^3\norm{\g_t}^2] \leq k^3\log(T+1)
	\end{align}
	Substituting these into \eqref{thm-storm-final}, we obtain the bound
	\begin{align}
		&2\EE[f(\x_{T+1}) - f^\star] +\sum_{t=1}^T \EE[\eta_t \norm{\nabla f(\x_t)}^2] \nonumber\\
		&\leq 4(f(\x_1)-f^\star) + \frac{G^2}{L}\left[1+128\log(T+1)\right] =: M_T.\label{storm-mt}
	\end{align}
	While the inequality here is very similar to that in the proof of \cite[Theorem 1]{Cutkosky2019_NIPS}, the bound on $\sum_{t=1}^T\norm{\g_t}^2$ now involves $\norm{\nabla f(\x_t)}^2$ from Lemma \ref{lem-var} and hence requires some changes. 
	Appendix~\ref{lem-mt} completes the conversion of this weighted bound into \eqref{eq-storm-rate}. 
%	\begin{align}\label{storm-bound}
%		\EE\norm{\nabla f(\hx)} \leq 4(LM_T)^{3/4}\left(\tfrac{\alpha}{GT}\right)^{1/2} + 2\sqrt{LM_T}\left(\tfrac{\alpha \sigma}{GT}\right)^{1/3}
%	\end{align}
\end{IEEEproof}

Theorem \ref{thm-storm} results in an iteration complexity of $\Ot(\frac{\alpha}{\epsilon^2} + \frac{\alpha \sigma}{\epsilon^3})$, which matches that of STORM for $\alpha = 1$. Additionally, since $\alpha$ appears only linearly in the iteration complexity, the degradation due to restricting each iteration to an $\ell$-dimensional subspace is controlled by the ratio $\alpha=d/\ell$. Thus, SSD-STORM retains the convergence behavior of STORM while allowing the gradient estimation and surrogate construction to be carried out over a lower-dimensional subspace. The result, however, relies on the boundedness condition in Assumption \ref{as-G} and on the corresponding parameter choices involving $G$ and $L$. We next develop an adaptive variant that removes this additional boundedness requirement.

\subsection{Performance Analysis of SSD-AdaSTORM}\label{sec:ada-performance}
We begin with a tracking lemma.  

\begin{lemma}\label{lem-track-ada}
	Under Assumptions \ref{as-smooth}--\ref{as-var}, Algorithm \ref{alg:ssd-storm} with parameters in \eqref{para-adastorm} and initialization \eqref{ada-init} satisfies:
	\begin{align}
		&\sum_{t=1}^{T} \EE[\eta_t\norm{\e_t}^2] \leq 4\norm{\nabla f(\x_1)}^2 + \frac{9}{2}\sigma^2  \nonumber\\
		& + \frac{1}{2}\sum_{t=1}^{T} \EE[\eta_t\norm{\nabla f(\x_t)}^2] + 8b_T^2 L^2 \sum_{t=1}^T\EE[\eta_t^3\norm{\d_t}^2].\label{ada-track-bnd}
	\end{align}
\end{lemma}

\begin{IEEEproof}
	The proof follows~\cite[(11)--(13)]{AdaSTORM}, with modifications to account for $\alpha$. We rewrite $\w_t$ in \eqref{wt} as 
	\begin{align}
		\w_t &:=a\left(\g_{t-1\mid t}-\nabla f(\x_{t-1})\right) \nonumber\\
		&+\left[\g_t-\g_{t-1\mid t} -\left(\nabla f(\x_t)-\nabla f(\x_{t-1})\right)\right].
	\end{align}
	Taking squared norm and conditional expectation, the use of Young's inequality yields
	\begin{align}
		\EEt{\norm{\w_t}^2} &\leq 2a^2\EEt{\norm{\g_{t-1\mid t}-\nabla f(\x_{t-1})}^2} \\
		&+2\EEt{\norm{\g_t-\g_{t-1\mid t} -\left(\nabla f(\x_t)-\nabla f(\x_{t-1})\right)}^2}\nonumber\\
		&\leqtext{\eqref{gt1-var}--\eqref{gt-diff}} 2a^2((\alpha-1)\norm{\nabla f(\x_{t-1})}^2 + \alpha \sigma^2) \nonumber\\
		&\hspace{1cm}+ 2\alpha L^2\eta_{t-1}^2\norm{\d_{t-1}}^2
	\end{align}
	Substituting in \eqref{lem-track-etnorm}, multiplying by $\eta_{t-1}$, and using $(1-a)^2 \leq (1-a)$, we obtain
	\begin{align}
		&\Et{\eta_t\norm{\e_t}^2} \leqtext{\eqref{para-adastorm}} \EEt{\eta_{t-1}\norm{\e_t}^2} \leq (1-a)\eta_{t-1}\norm{\e_{t-1}}^2 \\
		&+2a^2\eta_{t-1}((\alpha-1)\norm{\nabla f(\x_{t-1})}^2 + \alpha \sigma^2)\nonumber\\
        &+2\alpha L^2\eta_{t-1}^3\norm{\d_{t-1}}^2 \nonumber
	\end{align}
	Taking full expectation, adding for $t = 2, \ldots, T+1$, and rearranging, we obtain
	\begin{align}
		&\sum_{t=1}^{T} \EE[\eta_t\norm{\e_t}^2] \leq \frac{1}{a}\EE[\eta_1\norm{\e_1}^2] + 2a\alpha \sigma^2\sum_{t=1}^{T}\EE[\eta_t] \label{track-bnd1}\\
		& + 2a(\alpha-1)\sum_{t=1}^{T} \EE[\eta_t\norm{\nabla f(\x_t)}^2] + \frac{2\alpha L^2}{a} \sum_{t=1}^{T}\EE[\eta_t^3\norm{\d_t}^2]\nonumber
	\end{align}
	For the initialization-dependent term, we first bound $\eta_1 \leq b_T^{-1}$. Since the gradient estimates in the initial batch are independent and unbiased, we have 
	\begin{align}
		\frac{1}{a}\EE[\eta_1\norm{\e_1}^2]&\leq b_T^{-1}\frac{4b_T^2}{\alpha}\frac{1}{B_0^2}\sum_{b=1}^{B_0} \EE\norm{\g_1^{(b)} - \nabla f(\x_1)}^2\nonumber\\
		&\leq 4\norm{\nabla f(\x_1)}^2 + 4\sigma^2
	\end{align}
	where we have used $B_0 = \lceil b_T \rceil \geq b_T$ and $\alpha \geq 1$. The second term in \eqref{track-bnd1} can likewise be bounded using $b_T^3 = \alpha^2T$ as
	\begin{align}
		2a\alpha\sigma^2\sum_{t=1}^{T} \EE[\eta_t] \leqtext{\eqref{para-adastorm}} \frac{\alpha}{(2b_T)^2}\frac{2\alpha \sigma^2 T}{b_T} = \frac{\sigma^2}{2}.
	\end{align}
	Substituting these and using $2a(\alpha-1) \leq \frac{1}{2}$ from \eqref{para-adastorm} into \eqref{track-bnd1}, we obtain the required inequality.
\end{IEEEproof}
The initialization, variance, and iterate-difference terms in \eqref{ada-track-bnd} play the same roles as those in~\cite[Eq.~(11)]{AdaSTORM}. The additional gradient-dependent term arises from random-subspace projection through \eqref{gt-var}. 

We now establish the convergence guarantee for SSD-AdaSTORM. 

\begin{theorem}\label{thm-adastorm}
	Under Assumptions \ref{as-smooth} and \ref{as-var}, Algorithm \ref{alg:ssd-storm} with parameters in \eqref{para-adastorm} and initialization \eqref{ada-init} satisfies
	\begin{align}
		\EE\norm{\nabla f(\hx)} &\leq M_L\left(\tfrac{\alpha}{T}\right)^{1/3}
	\end{align}	
	where $M_L$ depends only on $L$, $\rho$, $\x_1$, and $\sigma^2$ as
	\begin{align}
		M_L &:= \tfrac{1}{2}+ 2(f(\x_1) - f^\star) + 4\norm{\nabla f(\x_1)}^2 \nonumber\\
		&+ \tfrac{2}{1-3\rho}[16(1+L)]^{\frac{1-\rho}{\rho}} + \tfrac{9}{2}\sigma^2
	\end{align}
\end{theorem}

\begin{IEEEproof}
	For convenience, define
	\begin{align}
		z_T := \frac{1}{b_T}\sum_{t=1}^{T}\norm{\d_t}^2
	\end{align}
	so that $\eta_T^{-1} = b_T\max\{1,z_T^{\rho}\}$. Applying the Cauchy--Schwarz inequality and then Young's inequality gives
	\begin{align}
		&\EE\norm{\nabla f(\hx)} = \tfrac{1}{T}\sum\nolimits_{t=1}^T \EE\norm{\nabla f(\x_t)}\\
		&\leq \EE\left(\tfrac{1}{T\eta_T}\sum\nolimits_{t=1}^T \eta_t\norm{\nabla f(\x_t)}^2\right)^{1/2} \\
		&\leq \left(\tfrac{b_T}{T}\right)^{1/2}\tfrac{1}{2}\EE[\max\{1,z_T^\rho\} + \sum\nolimits_{t=1}^T \eta_t\norm{\nabla f(\x_t)}^2]\label{ada-norm-bound}
	\end{align}
	Here, since $\left(\frac{b_T}{T}\right)^{1/2} = \left(\frac{\alpha}{T}\right)^{1/3}$, it remains to prove that the term multiplying it is $\cO(1)$. To this end, we take expectations in \eqref{descent} and sum over $t=1,\ldots,T$ to obtain
	 \begin{align}
	 	&2\EE[f(\x_{T+1}) - f(\x_1)] \leq -\sum_{t=1}^{T}\EE[\eta_t\norm{\nabla f(\x_t)}^2] \nonumber\\
	 	&  +\sum_{t=1}^{T} \EE[\eta_t\norm{\e_t}^2] - \sum_{t=1}^{T}\EE[\eta_t(1-\eta_tL)\norm{\d_t}^2] \\
	 	&\leqtext{\eqref{ada-track-bnd}}  -\frac{1}{2}\sum_{t=1}^{T}\EE[\eta_t\norm{\nabla f(\x_t)}^2] + 4\norm{\nabla f(\x_1)}^2\nonumber\\
	 	&   - \sum_{t=1}^{T}\EE[\eta_t(1-\eta_tL-8b_T^2L^2\eta_t^2)\norm{\d_t}^2] + \frac{9}{2}\sigma^2 \label{ada-step}
	 \end{align}
 	
 	Observe here that the second and fourth terms are $\cO(1)$. We now bound the third term on the right as in the proof of \cite[Lemma 2]{AdaSTORM}. Using \eqref{para-adastorm} and \cite[Lemma 1]{AdaSTORM}, we obtain
 	\begin{align}
 		&\sum_{t=1}^{T}\eta_t^2\norm{\d_t}^2 \leq \frac{1}{b_T^{2(1-\rho)}}\sum_{t=1}^{T}\frac{\norm{\d_t}^2}{\big(\sum_{i=1}^t \norm{\d_i}^2\big)^{2\rho}} \nonumber\\
 		&\leq \frac{1}{(1-2\rho)b_T}\Big(\frac{1}{b_T}\sum_{t=1}^{T}\norm{\d_t}^2\Big)^{1-2\rho} \leq \frac{z_T^{1-2\rho}}{1-2\rho}
 	\end{align}
 	Similarly, we can obtain
 	\begin{align}
 		\sum_{t=1}^{T}\eta_t^3\norm{\d_t}^2 \leq \frac{z_T^{1-3\rho}}{(1-3\rho)b_T^2}
 	\end{align}
  	Since $\eta_t\geq\eta_T$, we also have 
 	\begin{align}
 		\sum_{t=1}^{T}\eta_t\norm{\d_t}^2 \geq \min\{z_T, z_T^{1-\rho}\} 
 	\end{align}
	Finally, we note that for $A = \frac{4L}{\sqrt{1-3\rho}}$, we have
 	\begin{align}
 		\frac{L}{1-2\rho} < 3L \leq \frac{4L}{\sqrt{1-3\rho}} = A \\
 		\frac{8L^2}{1-3\rho} \leq \frac{16L^2}{1-3\rho} = A^2.
 	\end{align}
 	Hence, we can combine the three terms and use Lemma \ref{lem-x-bound}, which yields
 	\begin{align}
 		- &\sum_{t=1}^{T}\EE[\eta_t(1-\eta_tL-8b_T^2L^2\eta_t^2)\norm{\d_t}^2] \\
 		&\leq -\frac{\EE[\min\{z_T,z_T^{1-\rho}\}]}{2} + \tfrac{2}{1-3\rho}[16(1+L)]^{\frac{1-\rho}{\rho}}
 	\end{align}
 	Substituting into \eqref{ada-step} and using $f(\x_{T+1}) \geq f^\star$, we obtain
 	\begin{align}
 		&\sum_{t=1}^{T}\EE[\eta_t\norm{\nabla f(\x_t)}^2] \leq 4\EE[f(\x_1) - f^\star] + 8\norm{\nabla f(\x_1)}^2\nonumber\\
 		&   -\EE[\min\{z_T,z_T^{1-\rho}\}] + \tfrac{4}{1-3\rho}[16(1+L)]^{\frac{1-\rho}{\rho}} + 9\sigma^2 \label{ada-step2}
 	\end{align}
 	Since $\max\{1,z_T^\rho\} - \min\{z_T,z_T^{1-\rho}\}\leq 1$, substituting into \eqref{ada-norm-bound}, we obtain
 	\begin{align}
 		\EE\norm{\nabla f(\hx)} &\leq \left(\tfrac{\alpha}{T}\right)^{1/3}(\tfrac{1}{2}+ 2(f(\x_1) - f^\star) + 4\norm{\nabla f(\x_1)}^2 \nonumber\\
 		&+ \tfrac{2}{1-3\rho}[16(1+L)]^{\frac{1-\rho}{\rho}} + \tfrac{9}{2}\sigma^2  )
 	\end{align}
\end{IEEEproof}

%The main differences from the AdaSTORM analysis occur in \eqref{eq:ada-projection-absorb}, \eqref{eq:ada-scaling-cancel}, and \eqref{eq:ada-average-grad}. Retaining $H_T$ permits the absorption of the gradient-dependent projection error, while the joint scaling of $a$, $b_T$, and $B_0$ keeps the accumulated error bound independent of $\alpha$ and $T$. The final inverse-stepsize argument converts the weighted stationarity bound directly to a uniform-output guarantee, instead of separately bounding the recursive direction and its estimation error as in \cite[Eq.~(16) and Lemma~3]{AdaSTORM}.

Theorem \ref{thm-adastorm} results in an iteration complexity of $\mathcal O(\alpha/\epsilon^3)$ for fixed problem parameters and
$\rho$. For $\alpha=1$, the rate reduces to that of \cite[Theorem~1]{AdaSTORM}. Moreover, $B_0\leq T$ when $T\geq\alpha$, so the additional initialization estimates do not change this complexity order when counting calls to the estimation routines.

\section{Experiments}
\label{sec : exp}
We evaluate the proposed methods on two synthetic benchmarks, an elliptic
PDE inverse problem, an epidemiological benchmark, and stochastic
wind-farm control. We compare objective values and the evaluations
required to reach prescribed targets. These empirical criteria complement
the guarantees in Section~\ref{sec:convergence}, which bound the expected
gradient norm of a uniformly sampled iterate after a fixed number of
iterations. 

\subsection{Rosenbrock Benchmark}
\label{sec:stoch-rosenbrock}

We first consider a \(100\)-dimensional stochastic Rosenbrock problem
to assess the proposed algorithms on a non-convex objective characterized
by a narrow and strongly curved valley. For a design vector
\(\boldsymbol{a}\in\mathbb{R}^{d}\), with \(d=100\), the deterministic
Rosenbrock objective is
% Here a is the benchmark decision vector, denoted by x in the general formulation.
\begin{equation}
R(\boldsymbol{a})
=
\sum_{i=1}^{d-1}
\left[
100\bigl(a_{i+1}-a_i^{2}\bigr)^{2}
+
\bigl(1-a_i\bigr)^{2}
\right].
\label{eq:det-rosenbrock}
\end{equation}

Each stochastic simulator evaluation returns a noisy observation of the
deterministic objective. Specifically, for every simulator call, an
independent realization
\(\varepsilon\sim\mathcal{N}(0,1)\)
is drawn, and the simulator output is defined as
\begin{equation}
Y(\boldsymbol{a},\varepsilon)
=
R(\boldsymbol{a})
+
0.01\varepsilon.
\label{eq:stoch-rosenbrock}
\end{equation}
Since \(\mathbb{E}[\varepsilon]=0\), the stochastic simulator output is
an unbiased observation of the deterministic Rosenbrock objective:
\begin{equation}
\mathbb{E}_{\varepsilon}
\left[
Y(\boldsymbol{a},\varepsilon)
\right]
=
R(\boldsymbol{a}).
\label{eq:stoch-rosenbrock-unbiased}
\end{equation}
Consequently,
\begin{equation}
\arg\min_{\boldsymbol{a}}
\mathbb{E}_{\varepsilon}
\left[
Y(\boldsymbol{a},\varepsilon)
\right]
=
\arg\min_{\boldsymbol{a}}
R(\boldsymbol{a}),
\label{eq:stoch-rosenbrock-argmin}
\end{equation}
so minimizing the expected stochastic simulator response is equivalent
to minimizing the deterministic Rosenbrock objective in
\eqref{eq:det-rosenbrock}. Here, $\boldsymbol a$ is the decision vector
denoted by $\x$ in~\eqref{prob}.

We set the ambient dimension to \(d=100\). Both \textsc{SSD-STORM} and \textsc{SSD-AdaSTORM} use a subspace dimension of \(\ell=10\), yielding the subspace ratio \(\alpha=d/\ell=10\). At each outer iteration, a new
\(\ell\)-dimensional orthonormal basis is sampled, and simulator
evaluations are collected in the corresponding local subspace to
train the surrogate. At the first outer iteration, samples are
generated around the current iterate, whereas from the second outer
iteration onward the same local perturbations are evaluated around
both the current and previous iterates. This setting allows us to
examine whether the proposed low-dimensional surrogate construction
and subspace-based gradient estimation enable \textsc{SSD-STORM} and
\textsc{SSD-AdaSTORM} to attain the prescribed target with fewer
simulator evaluations than the considered baselines.

The narrow, curved valley makes this benchmark sensitive to errors in
the estimated search direction. The choice $d=100$ and $\ell=10$ allows
us to assess local surrogate learning in a reduced parameter space,
while the additive Gaussian noise tests the updates with noisy simulator
observations.
A common initial design is generated once according to
\begin{equation}
\boldsymbol{\a}_{0}
=
1.4\mathbf{1}_{d}
+
0.6\boldsymbol{u},
\qquad
u_i\overset{\mathrm{i.i.d.}}{\sim}\mathcal{U}(0,1).
\end{equation}
The resulting realization is used as the initial point for all compared methods. The objective trajectories are reported using the best monitored Rosenbrock value attained during optimization. The prescribed stopping target is
\(
R(\boldsymbol{\a})<4000,
\)
and each method terminates upon reaching this target or its specified maximum evaluation budget.
\begin{figure*}
\centering
\subfloat[Rosenbrock benchmark]{%
\includegraphics[width=0.48\linewidth]{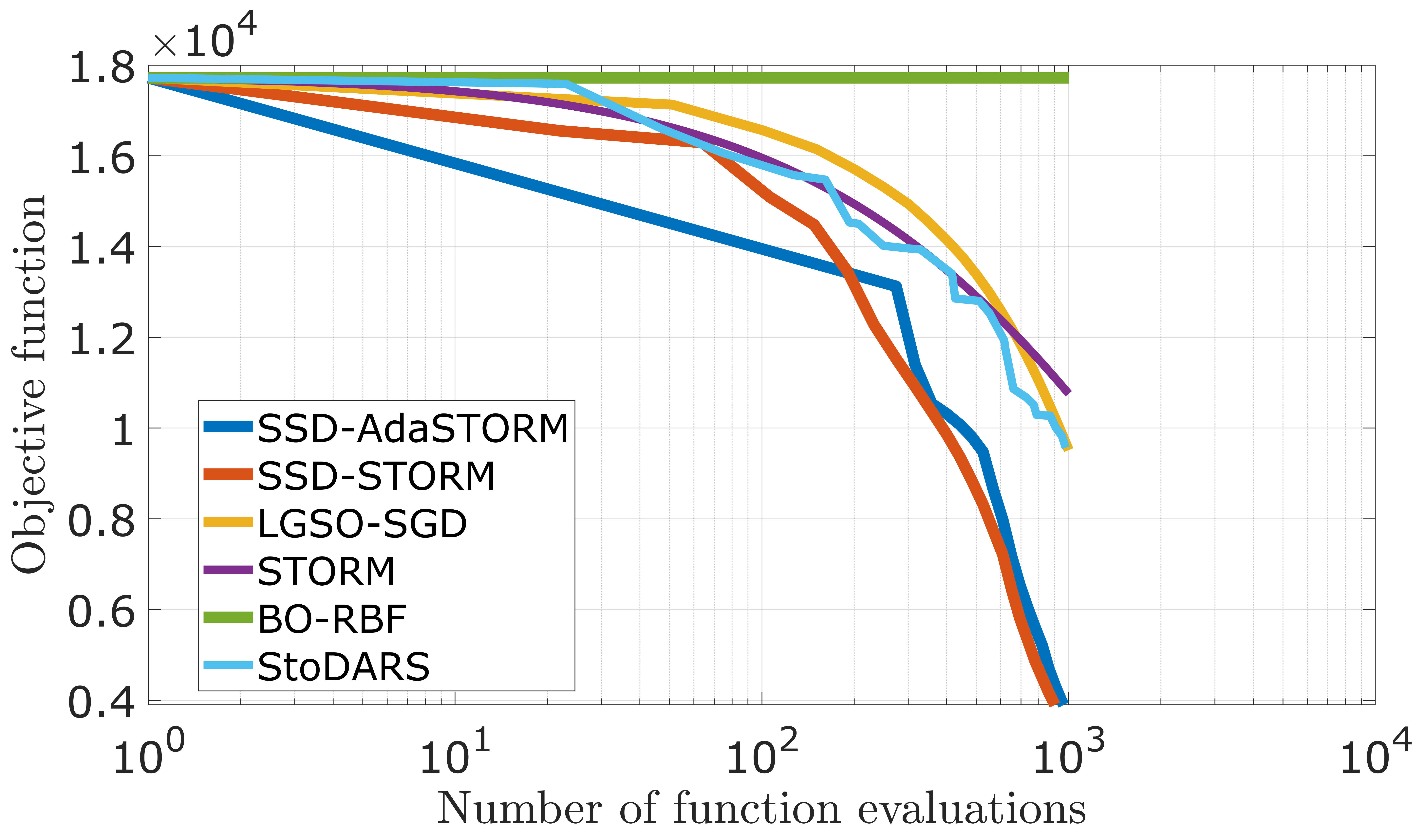}}
\subfloat[Submanifold quadratic benchmark]{% 
\includegraphics[width=0.48\linewidth]{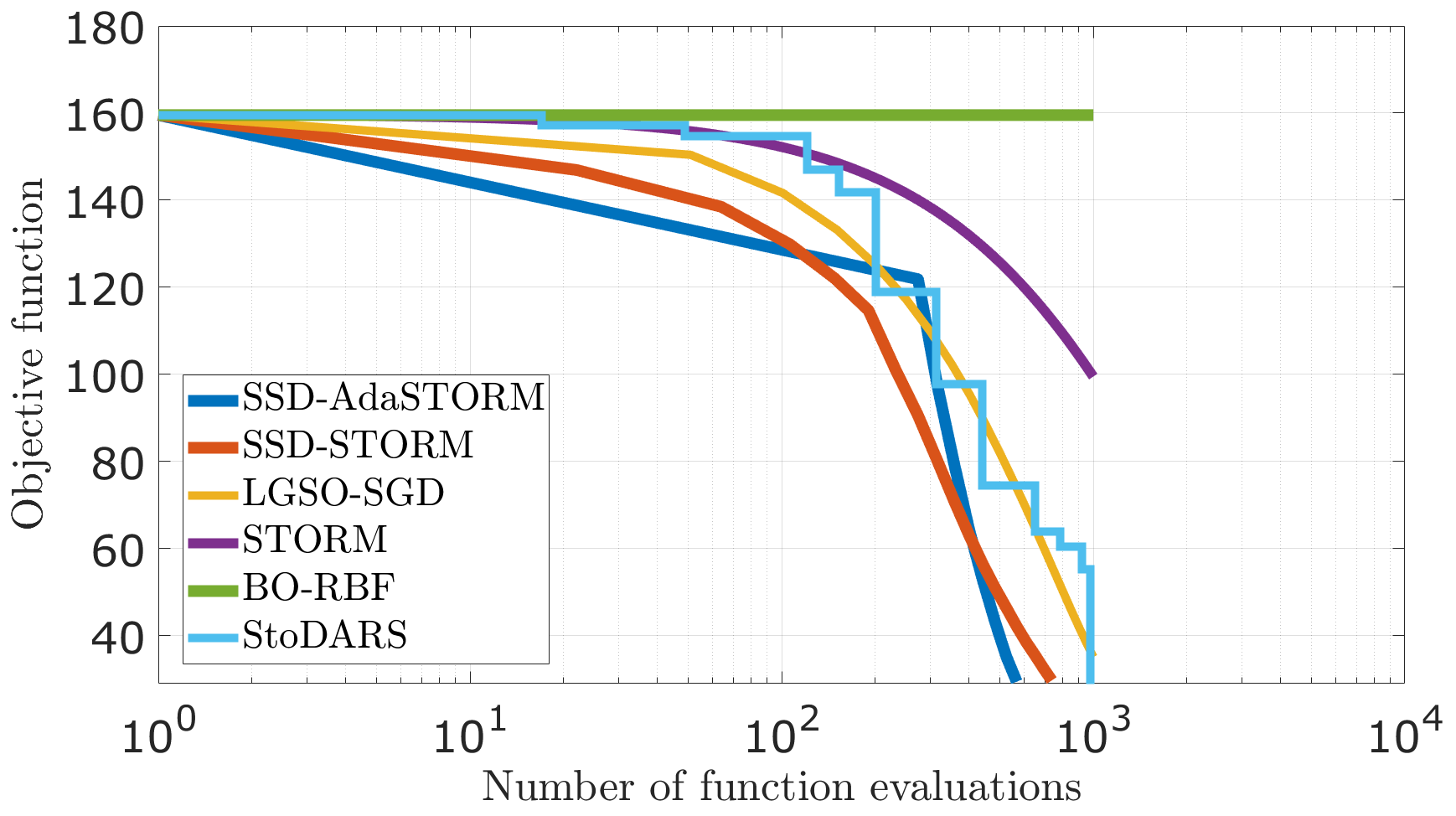}}
\caption{Best monitored objective values on the synthetic benchmarks. \label{Convergence plots}}
\end{figure*}
\subsection{Submanifold Quadratic Benchmark}
\label{subsec:submanifold-rosenbrock}

The second synthetic experiment considers a stochastic black-box
objective that varies only along a low-dimensional subspace. This
benchmark tests whether the proposed methods can exploit local
information when the ambient dimension exceeds the intrinsic dimension.

We consider a design vector
\(\boldsymbol{\psi}\in\mathbb{R}^{d}\), with ambient dimension
\(d=100\), and an intrinsic dimension \(r=10\). Here,
$\boldsymbol\psi$ is the decision vector denoted by $\x$ in~\eqref{prob}.
A fixed matrix
\(\mathbf A\in\mathbb{R}^{r\times d}\) with orthonormal rows is
constructed such that
\begin{equation}
\mathbf A\mathbf A^{\top}
=
\mathbf I_r.
\label{eq:submanifold-orthogonality}
\end{equation}
The matrix is generated once using a fixed random seed and is held
fixed for all optimization methods.
The ambient variable is mapped to the intrinsic coordinates according to
\begin{equation}
\mathbf z
=
\mathbf A\boldsymbol{\psi}
\in\mathbb{R}^{r},
\qquad r=10.
\label{eq:submanifold-map}
\end{equation}
The deterministic objective is defined as
\begin{equation}
\begin{aligned}
F(\boldsymbol{\psi})
&=
\sum_{i=1}^{r-1}
\left[
\bigl(z_i-z_{i+1}\bigr)^2
+
\bigl(1-z_i\bigr)^2
\right],
\\[-1mm]
&\hspace{3cm}
\mathbf z=\mathbf A\boldsymbol{\psi}.
\end{aligned}
\label{eq:submanifold-objective}
\end{equation}

Although the optimization variable belongs to
\(\mathbb{R}^{100}\), the objective depends on
\(\boldsymbol{\psi}\) only through the \(r=10\) intrinsic coordinates
of \(\mathbf A\boldsymbol{\psi}\). In particular,
\eqref{eq:submanifold-objective} is a sum of non-negative quadratic
terms and satisfies
\(
F^{\star}=0,
\)
with
\begin{equation}
F(\boldsymbol{\psi})=0
\quad\Longleftrightarrow\quad
\mathbf A\boldsymbol{\psi}=\mathbf 1_r.
\label{eq:submanifold-minimizer-condition}
\end{equation}
Indeed, since
\(\mathbf A\mathbf A^{\top}=\mathbf I_r\),
the matrix \(\mathbf A\) has full row rank \(r\), and hence its null
space has dimension
\begin{equation}
\dim\left(\ker(\mathbf A)\right)
=
d-r
=
90.
\end{equation}
For any
\(\mathbf v\in\ker(\mathbf A)\),
\(
\mathbf A(\boldsymbol{\psi}+\mathbf v)
=
\mathbf A\boldsymbol{\psi},
\)
and consequently
\(
F(\boldsymbol{\psi}+\mathbf v)
=
F(\boldsymbol{\psi}).
\)
Thus, the objective is invariant along the
\((d-r)\)-dimensional null space of \(\mathbf A\), while all
objective-relevant variation is contained in the
\(r\)-dimensional row space of \(\mathbf A\). This intrinsic subspace is not supplied to any of the optimization
algorithms.

The black-box simulator additionally introduces stochastic environmental
and observation effects. For each simulator call, we independently draw
\begin{equation}
\mu \sim \mathcal U[-10,10],
\qquad
\varepsilon_{1}\sim\mathcal N(0,1),
\qquad
\varepsilon_{2}\sim\mathcal N(0,1),
\end{equation}
where \(\mu\), \(\varepsilon_{1}\), and \(\varepsilon_{2}\) are
mutually independent. We define the scalar environmental input as
\(
\chi
=
\mu+\varepsilon_{1}.
\label{eq:submanifold-environment}
\)
Let
\(
\xi
\triangleq
(\mu,\varepsilon_{1},\varepsilon_{2})
\)
collect all sources of simulator randomness. The black-box simulator
returns the noisy observation
\begin{equation}
Y(\boldsymbol{\psi},\xi)
=
F(\boldsymbol{\psi})
+
\chi
+
\varepsilon_{2}.
\label{eq:submanifold-simulator}
\end{equation}
\begin{equation}
\Rightarrow
Y(\boldsymbol{\psi},\xi)
=
F(\boldsymbol{\psi})
+
\mu+\varepsilon_{1}+\varepsilon_{2}.
\label{eq:submanifold-simulator-expanded}
\end{equation}
Since
\(
\mathbb E[\mu]
=
\mathbb E[\varepsilon_{1}]
=
\mathbb E[\varepsilon_{2}]
=
0,
\)
the simulator output is an unbiased observation of the deterministic
objective. In particular,
\begin{equation}
\mathbb E_{\xi}
\left[
Y(\boldsymbol{\psi},\xi)
\right]
=
F(\boldsymbol{\psi}).
\label{eq:submanifold-unbiased}
\end{equation}
Consequently,
\begin{equation}
\arg\min_{\boldsymbol{\psi}}
\mathbb E_{\xi}
\left[
Y(\boldsymbol{\psi},\xi)
\right]
=
\arg\min_{\boldsymbol{\psi}}
F(\boldsymbol{\psi}),
\label{eq:submanifold-argmin-equivalence}
\end{equation}
so minimizing the expected stochastic simulator response is equivalent
to minimizing the deterministic objective in
\eqref{eq:submanifold-objective}.

All algorithms are initialized from the same ambient-space point,
\begin{equation}
    \boldsymbol{\psi}_{0}
    =
    2\mathbf 1_{100}.
    \label{eq:submanifold-initial}
\end{equation}
For reporting convergence, we evaluate the exact expected objective
\(F(\boldsymbol{\psi})\) in
\eqref{eq:submanifold-objective}, rather than plotting an individual
noisy simulator realization. 
The common stopping threshold is
\(
    F(\boldsymbol{\psi})<30.
    \label{eq:submanifold-target}
\) 
For both \textsc{SSD-STORM} and \textsc{SSD-AdaSTORM}, the random
search-subspace dimension is fixed at
\(
    \ell=10;
    \alpha=\frac{d}{\ell}=10.
\)
At every outer iteration, an orthonormal basis
\(
\mathbf P_t\in\mathbb{R}^{100\times10}
\)
is generated. Local perturbations are constructed inside the
\(\ell\)-dimensional search subspace using
\(
    N_{\mathrm{nbr}}
    =
    2\ell+1
    =
    21
\)
subspace coordinates and a neighborhood radius
\(\varepsilon=0.2\). 

At the first outer iteration, the simulator is evaluated at these
\(21\) perturbed points around the current iterate. From the second
outer iteration onward, the same \(21\) subspace perturbations are
evaluated around both the current and previous iterates. The two
anchors use identical perturbations and identical environmental
samples. Thus, each subsequent outer iteration generates \(42\) fresh
simulator observations before compatible samples from earlier
iterations are reused for surrogate training.

This experiment combines a tenfold difference between the ambient and
intrinsic dimensions with additive observation noise. We compare
\textsc{SSD-STORM} and \textsc{SSD-AdaSTORM} with
\textsc{LGSO-SGD}, \textsc{STORM}, \textsc{StoDARS}, and an
RBF-kernel Bayesian-optimization baseline (\textsc{BO-RBF}), using the
same initial design and deterministic stopping objective.

Figure~\ref{Convergence plots}(a) shows the best-so-far objective value
as a function of the number of simulator/oracle evaluations for the
Rosenbrock benchmark described in Section~\ref{sec:stoch-rosenbrock}.
The horizontal axis uses a logarithmic scale. In the representative
trial shown in the figure, all methods are initialized from the same
design, whose objective value is approximately $1.772\times 10^{4}$.
All methods are evaluated under a common budget of $1000$
simulator/oracle evaluations, with the prescribed target
$R(\boldsymbol{a})<4000$. In this realization,
\textsc{SSD-STORM} reaches the target first, attaining
$R(\boldsymbol{a})=3886.03$ after $903$ simulator evaluations.
\textsc{SSD-AdaSTORM} also reaches the target within the common budget,
using $987$ evaluations and attaining an objective value of
$R(\boldsymbol{a})=3761.01$. In contrast, \textsc{LGSO-SGD},
\textsc{STORM}, \textsc{BO-RBF}, and \textsc{StoDARS} do not reach
the prescribed target within $1000$ evaluations; their final best
objective values in this realization are $9515.09$, $10756.4$,
approximately $1.772\times10^{4}$, and $9567.12$, respectively.
We repeat the experiment over multiple independent trials. Table~\ref{tab:rosenbrock_multiseed}
reports the success frequency, the median number of evaluations required
to reach the target among successful trials, and the median wall-clock
time over all trials. A trial is declared successful if
$R(\boldsymbol{a})<4000$ is achieved within the common budget of
$1000$ evaluations. \textsc{SSD-AdaSTORM} achieves the highest success
frequency, $66.7\%$, with a median calls-to-target of $924$ and a median
wall-clock time of $227.46$~s. \textsc{SSD-STORM} achieves a success
frequency of $33.3\%$ and, among its successful trials, requires a median
of $903$ evaluations to reach the target, with a median wall-clock time
of $232.43$~s. In contrast, \textsc{LGSO-SGD}, \textsc{STORM},
\textsc{BO-RBF}, and \textsc{StoDARS} have a success frequency of
$0\%$ within the prescribed evaluation budget. Their median wall-clock
times are $164.54$~s, $0.03$~s, $132.31$~s, and $0.13$~s, respectively. Thus, \textsc{SSD-STORM} uses slightly fewer evaluations among
successful trials, whereas \textsc{SSD-AdaSTORM} succeeds in a larger
fraction of the reported trials. The wall-clock results also show the
additional cost of surrogate training on this inexpensive benchmark.

\begin{table}[t]
\centering
\caption{Performance on the stochastic Rosenbrock benchmark over multiple
independent trials under a common budget of $1000$ simulator/oracle
evaluations.}
\label{tab:rosenbrock_multiseed}
\footnotesize
\setlength{\tabcolsep}{4.5pt}
\begin{tabular}{lccc}
\hline
\textbf{Method}
& \textbf{Success}
& \textbf{Median Calls}
& \textbf{Median Time} \\
& \textbf{Frequency}
& \textbf{to Target}
& \textbf{(s)} \\
\hline
\textsc{SSD-AdaSTORM}
& $\mathbf{66.7\%}$
& $924$
& $227.46$ \\

\textsc{SSD-STORM}
& $33.3\%$
& $\mathbf{903}$
& $232.43$ \\

\textsc{LGSO-SGD}
& $0\%$
& --
& $164.54$ \\

\textsc{STORM}
& $0\%$
& --
& $0.03$ \\

\textsc{BO-RBF}
& $0\%$
& --
& $132.31$ \\

\textsc{StoDARS}
& $0\%$
& --
& $0.13$ \\
\hline
\end{tabular}

\vspace{1mm}
\parbox{0.96\columnwidth}{\footnotesize
Median calls-to-target is computed over successful trials only. A dash
indicates that the target was not reached in any trial within the
prescribed evaluation budget.}
\end{table}

We next consider Fig.~\ref{Convergence plots}(b), which reports the
best-so-far objective value as a function of the number of
simulator/oracle evaluations for the submanifold quadratic benchmark
in Section~\ref{subsec:submanifold-rosenbrock}. All methods are evaluated
under a common budget of $1000$ simulator/oracle evaluations, and we use
the target criterion
\(
F(\boldsymbol{\psi}) < 30.
\)
Within each run, all methods are initialized from the same design and are
evaluated on the same problem instance. Across multiple independent trials, \textsc{SSD-STORM} reaches the
prescribed target with a success frequency of $100\%$ and a median
calls-to-target of $945$. \textsc{SSD-AdaSTORM} achieves a success
frequency of $66.7\%$, and, among its successful trials, requires
a median of $735$ simulator evaluations to reach the target. \textsc{StoDARS} achieves
a success frequency of $50.0\%$ and, among its successful trials, requires a median of $976$ simulator evaluations to reach the target.
In contrast, \textsc{LGSO-SGD}, \textsc{STORM}, and \textsc{BO-RBF}
do not attain the target within the prescribed evaluation budget,
corresponding to a success frequency of $0\%$ for each method.
Among the six methods, \textsc{SSD-STORM} has the highest observed
success frequency, while \textsc{SSD-AdaSTORM} has the lowest median
calls-to-target among successful trials. \textsc{StoDARS} reaches the
target in half of the reported trials and uses more evaluations among
successful trials than either proposed method. The median wall-clock
times over multiple independent trials are $201.18$~s for
\textsc{SSD-AdaSTORM}, $216.99$~s for \textsc{SSD-STORM},
$146.28$~s for \textsc{LGSO-SGD}, $0.03$~s for \textsc{STORM},
$3.32$~s for \textsc{BO-RBF}, and $0.12$~s for \textsc{StoDARS}.
The proposed methods therefore improve target attainment in these
trials, with additional computational cost for surrogate training.
Table~\ref{tab:submanifold_stats} summarizes these results.

\begin{table}[t]
\centering
\caption{Performance on the submanifold quadratic benchmark over multiple
independent trials. The common evaluation budget is $1000$, and success is
defined as reaching $F(\boldsymbol{\psi})<30$.}
\label{tab:submanifold_stats}
\footnotesize
\setlength{\tabcolsep}{4.5pt}
\begin{tabular}{lccc}
\hline
\textbf{Method}
& \textbf{Success}
& \textbf{Median Calls}
& \textbf{Median Time} \\
& \textbf{Frequency}
& \textbf{to Target}
& \textbf{(s)} \\
\hline
\textsc{SSD-AdaSTORM}
& $66.7\%$
& $\mathbf{735}$
& $201.18$ \\

\textsc{SSD-STORM}
& $\mathbf{100\%}$
& $945$
& $216.99$ \\

\textsc{LGSO-SGD}
& $0\%$
& --
& $146.28$ \\

\textsc{STORM}
& $0\%$
& --
& $0.03$ \\

\textsc{BO-RBF}
& $0\%$
& --
& $3.32$ \\

\textsc{StoDARS}
& $50.0\%$
& $976$
& $0.12$ \\
\hline
\end{tabular}

\vspace{1mm}
\parbox{0.96\columnwidth}{\footnotesize
Median calls-to-target is computed over successful trials only.
A dash indicates that the target was not reached in any trial
within the prescribed evaluation budget.}
\end{table}

\subsection{Elliptic PDE Benchmark}
\label{subsec:elliptic-pde}

We next consider the elliptic PDE inverse problem
introduced in Section~\ref{sec:prob-stmt}~\cite{breaz2024rml,constantineASdatasets},
with a forward simulator defined as
\begin{equation}
G:\Rn^{100}\rightarrow\Rn^{7},
\label{eq:elliptic-forward}
\end{equation}
where the input represents the parameters of a
spatially varying conductivity field, and the
output comprises seven measurements of the PDE
solution. Specifically, on the spatial domain
$\Omega=(0,1)^2$, we consider
\begin{equation}
-\nabla\cdot
\left(\kappa(\boldsymbol{s};\x)
\nabla u(\boldsymbol{s};\x)\right)=1,
\quad \boldsymbol{s}\in\Omega,
\label{eq:elliptic-governing}
\end{equation}
where $\x\in\Rn^{100}$ and
$\kappa(\boldsymbol{s};\x)
=\exp(\sum_{j=1}^{100}x_j\phi_j(\boldsymbol{s}))$.
The functions $\phi_j$ are constructed from the
dominant modes of an exponential covariance kernel.
Homogeneous Dirichlet conditions are imposed on
the left, upper, and lower boundaries, and a
zero-flux Neumann condition is imposed on the
right boundary. The forward problem is evaluated
using a finite-volume discretization on a
$33\times33$ spatial grid, with seven
equally spaced measurements along the right
boundary. The numerical simulator is implemented
following the structure of the Active Subspaces
elliptic-PDE benchmark
\cite{constantineASdatasets}.

Given observations
$\y_{\mathrm{obs}}
=G(\x^{\dagger})+
\sigma_{\mathrm{obs}}\boldsymbol{\varepsilon}$, where
$\x^{\dagger}\sim
\mathcal{N}(\boldsymbol{0},\mathbf I_{100})$,
$\boldsymbol{\varepsilon}\sim
\mathcal{N}(\boldsymbol{0},\mathbf I_7)$,
and $\sigma_{\mathrm{obs}}=0.01\|G(\x^{\dagger})\|_2
\approx2.261637\times10^{-3}$,
the data-fitting loss is defined as
$R(\y)=\frac{1}{2\sigma_{\mathrm{obs}}^2}
\|\y-\y_{\mathrm{obs}}\|_2^2$.
Including quadratic regularization, we minimize
the negative log-posterior objective
\begin{equation}
F(\x)=
\frac{1}{2\sigma_{\mathrm{obs}}^2}
\left\|G(\x)
-\y_{\mathrm{obs}}\right\|_2^2
+\frac{1}{2}\|\x\|_2^2.
\label{eq:elliptic-map}
\end{equation}
The noisy observations are generated once and
remain fixed during optimization, so the
objective evaluations are deterministic. Each
evaluation of $F(\x)$ requires one forward
PDE solve.

All methods are initialized at
$\x_0=\boldsymbol{0}_{100}$, for which
$F(\x_0)=5.14407681$, and are assigned
a common upper budget of $1000$ online
PDE evaluations.

\begin{figure}[h]
\centering
\includegraphics[width=\linewidth]
{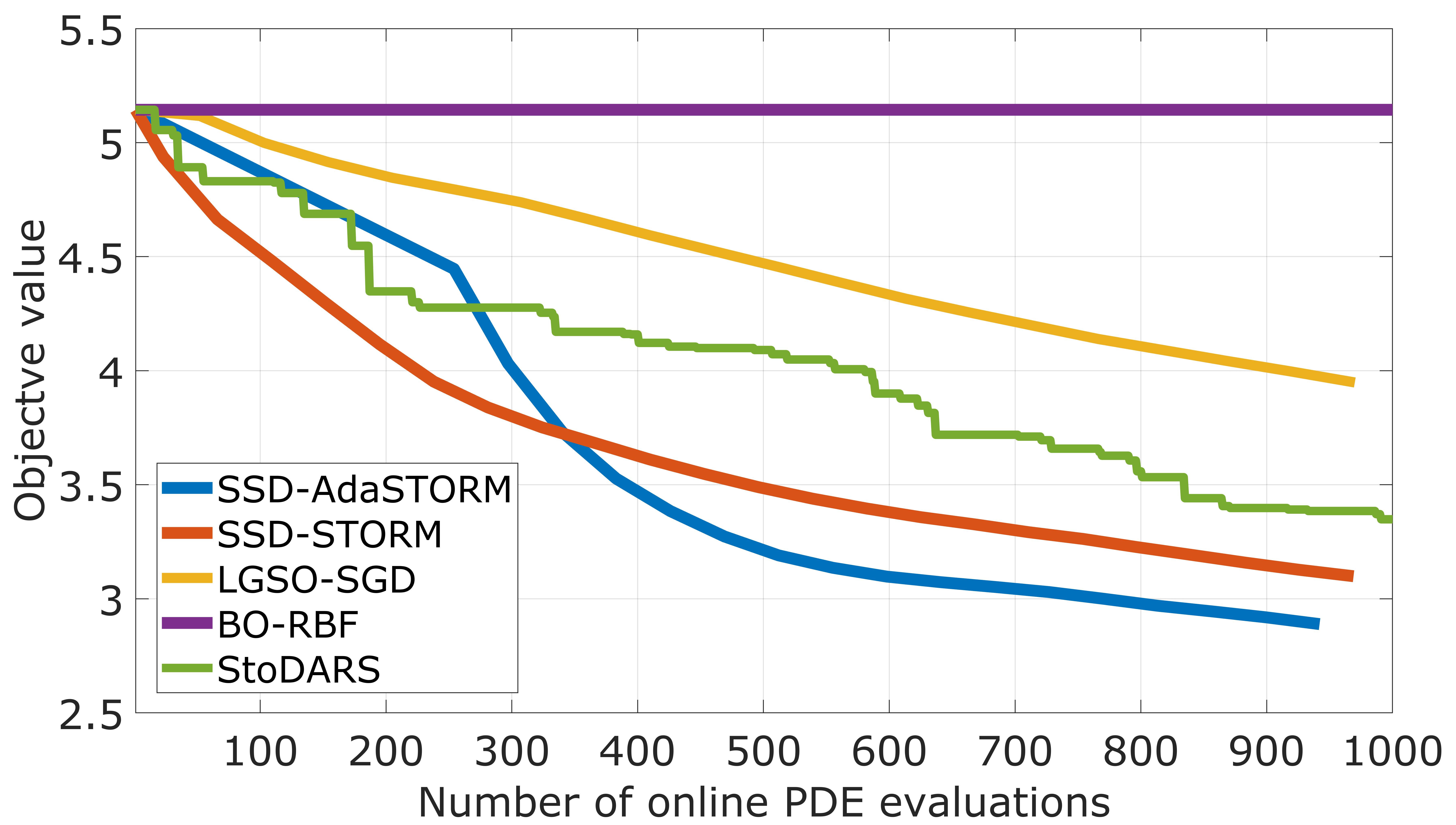}
\caption{Convergence of the five optimization methods
on the $100$-dimensional elliptic-PDE benchmark with
seven output measurements. The curves show the
best recorded objective value versus the number
of online PDE evaluations.}
\label{fig:elliptic-pde-convergence}
\end{figure}

Figure~\ref{fig:elliptic-pde-convergence} shows a representative
trial. \textsc{SSD-AdaSTORM} attains the lowest recorded objective,
$2.8892$, after $942$ PDE evaluations. \textsc{SSD-STORM} attains
$3.0991$ after $969$ evaluations. The former objective is approximately
$6.8\%$ lower and is obtained using $27$ fewer evaluations.
\textsc{StoDARS} and \textsc{LGSO-SGD} attain objective values of
$3.3487$ and $3.9486$, respectively, while \textsc{BO-RBF} does not
improve upon the initial objective in this trial.

\begin{table}[t]
\centering
\caption{Performance on the elliptic PDE benchmark over multiple
independent trials. The common evaluation budget is $1000$, and success is
defined as reaching $F(\x)<3.5$.}
\label{tab:pde}
\footnotesize
\setlength{\tabcolsep}{4.5pt}
\begin{tabular}{lccc}
\hline
\textbf{Method}
& \textbf{Success}
& \textbf{Median Calls}
& \textbf{Median Time} \\
& \textbf{Frequency}
& \textbf{to Target}
& \textbf{(s)} \\
\hline
\textsc{SSD-AdaSTORM}
& $\mathbf{100\%}$
& $\mathbf{426}$
& $179.90$ \\

\textsc{SSD-STORM}
& $66.7\%$
& $517.5$
& $182.43$ \\

\textsc{LGSO-SGD}
& $0\%$
& --
& $212.69$ \\

\textsc{BO-RBF}
& $0\%$
& --
& $104.37$ \\

\textsc{StoDARS}
& $100\%$
& $759$
& $\mathbf{0.93}$ \\

\hline
\end{tabular}

\vspace{1mm}
\parbox{0.96\columnwidth}{\footnotesize
Median calls-to-target is computed over successful trials only.
A dash indicates that the target was not reached in any trial
within the prescribed evaluation budget.}
\end{table}

Table~\ref{tab:pde} summarizes the success
frequencies, median PDE evaluations required
to reach the prescribed target, and median
wall-clock times across multiple independent
trials. \textsc{SSD-AdaSTORM} achieves a
$100\%$ success rate, requiring a median of $426$ PDE evaluations to reach the target
among successful trials,
compared with $517.5$ for \textsc{SSD-STORM}
and $759$ for \textsc{StoDARS}. This corresponds
to reductions of approximately $17.7\%$ and
$43.9\%$ in median evaluations relative to
\textsc{SSD-STORM} and \textsc{StoDARS},
respectively. While \textsc{SSD-STORM}
achieves a success rate of $66.7\%$,
both \textsc{LGSO-SGD} and \textsc{BO-RBF}
fail to reach the target within the
prescribed evaluation budget. In contrast,
\textsc{StoDARS} also achieves a $100\%$
success rate and exhibits the lowest
median wall-clock time of $0.93$~s,
reflecting its substantially lower
computational overhead.

In these trials, \textsc{SSD-AdaSTORM} reaches the target with the
fewest median PDE evaluations. \textsc{StoDARS} attains the same success
frequency with a substantially lower wall-clock time. The results
therefore distinguish the reduction in forward solves from the
computational cost of fitting the surrogate.

For the performance comparison, we subjected
\textsc{LGSO-SGD}, \textsc{SSD-STORM},
\textsc{SSD-AdaSTORM}, \textsc{BO-RBF},
and \textsc{StoDARS} to the same two-stage
hyperparameter search before conducting
the final performance evaluations.

\begin{enumerate}

\item \textbf{Coarse Latin hypercube sweep.}
Ten trials sampled hyperparameter configurations
from the broad search ranges specified in
Table~\ref{tab:hpt_ranges}. Each trial was
allocated a budget of $3000$ simulator
evaluations, irrespective of the optimizer,
and reported its best objective value
$F_{\min}$.

\item \textbf{Narrow Bayesian search.}
The three most promising regions identified
in the first stage were used to initialize
a $30$-trial tree-structured Parzen estimator
(TPE) search using Optuna v3.5.
The same per-method evaluation budgets and
random-seed policy were employed.
The hyperparameter configuration yielding
the lowest median $F_{\min}$ over three
independent trials was selected for the
final performance comparisons.

\end{enumerate}

Table~\ref{tab:hpt_ranges} presents the
coarse hyperparameter search ranges considered
for the optimizers. Logarithmic sampling
was employed for scale-dependent parameters,
whereas linear or categorical sampling
was used for the remaining parameters.
For \textsc{StoDARS}, the initial step
size $\Delta_0$ was selected from
$\{0.5,1\}$, while the number of samples
per function-value estimate $n_s$ was
varied over $\{1,2,3,4\}$.

\begin{table}[t]
\caption{Coarse hyperparameter search ranges
considered for the optimizers in the
elliptic PDE benchmark. Logarithmically
sampled ranges are marked ``log''.}
\label{tab:hpt_ranges}
\centering
\footnotesize
\setlength{\tabcolsep}{4pt}
\begin{tabular}{@{}lcc@{}}
\toprule
\textbf{Parameter}
& \textbf{Range}
& \textbf{Scale} \\
\midrule

LGSO learning rate $\eta$
& $10^{-3}\text{--}10^{-1}$
& log \\

Neighborhood radius $\varepsilon$
& $0.05\text{--}1$
& linear \\

SSD-STORM step-size constant $k$
& $10^{-2}\text{--}1$
& log \\

Subspace dimension $\ell$
& $\{5,10,20\}$
& categorical \\

BO-RBF initial length scale $\ell_{\mathrm{BO},0}$
& $10^{-1}\text{--}10^{1}$
& log \\

BO-RBF initial signal variance $\sigma_{f,0}^{2}$
& $10^{-1}\text{--}10^{2}$
& log \\

StoDARS initial step size $\Delta_0$
& $\{0.5,1\}$
& categorical \\

StoDARS sample size $n_s$
& $\{1,2,3,4\}$
& categorical \\

\bottomrule
\end{tabular}
\end{table}

The hyperparameters selected through the
two-stage tuning procedure were fixed
during the final performance evaluations.
For \textsc{SSD-STORM} and
\textsc{SSD-AdaSTORM}, the random-subspace
dimension was set to $\ell=10$, while
\textsc{StoDARS} employed $p=10$ for a
comparable subspace dimension.

The final \textsc{StoDARS} configuration
employed $\Delta_0=0.5$ and $n_s=2$.
For the GAN-based methods, the GAN
architecture and training settings,
including $400$ training epochs and
Adam parameters
$(\beta_1,\beta_2)=(0.5,0.999)$,
were held fixed during the final
comparisons. The selected method-specific
hyperparameters are summarized in
Table~\ref{tab:hpt_final}.

\begin{table}[t]
\caption{Final hyperparameter configurations
used in the elliptic PDE performance
experiments. A dash indicates an unused
parameter. Common GAN architecture and
training settings are held fixed.}
\label{tab:hpt_final}
\centering
\footnotesize
\setlength{\tabcolsep}{3.5pt}
\resizebox{\columnwidth}{!}{%
\begin{tabular}{@{}lcccccc@{}}
\toprule

\multirow{2}{*}{Optimizer}
& \multicolumn{3}{c}{LGSO family}
& \multicolumn{2}{c}{BO-RBF}
& \multicolumn{1}{c}{StoDARS} \\

\cmidrule(lr){2-4}
\cmidrule(lr){5-6}
\cmidrule(lr){7-7}

& $\eta$
& $\varepsilon$
& $k/\ell$
& $\ell_{\mathrm{BO},0}$
& $\sigma_{f,0}^{2}/\mathrm{jitter}$
& $\Delta_0/n_s$ \\

\midrule

LGSO-SGD
& $0.02$
& $0.2$
& --
& --
& --
& -- \\

SSD-STORM
& --
& $0.2$
& $0.17/10$
& --
& --
& -- \\

SSD-AdaSTORM
& --
& $0.2$
& $\text{--}/10$
& --
& --
& -- \\

BO-RBF
& --
& --
& --
& $0.8$
& $1/10^{-10}$
& -- \\

StoDARS
& --
& --
& --
& --
& --
& $0.5/2$ \\

\bottomrule
\end{tabular}%
}
\end{table}

\subsection{Ebola--Liberia \texorpdfstring{$\mathcal R_{0}$}{R0} Benchmark}
\label{subsec:ebola}
We next consider an eight-dimensional benchmark motivated by models
of the 2014 Ebola outbreak in Liberia. This example tests the proposed
methods with additive contact and observation noise in a bounded
parameter domain.

Our goal is to minimize the basic reproduction number~$\mathcal R_{0}$
by adjusting an eight-dimensional decision vector
\[
\boldsymbol{\theta}=
\bigl[\beta_{I},\beta_{F},\beta_{H},
\gamma_{E},\gamma_{I},\gamma_{H},\tau,p_{H}\bigr]^{\top},
\]
where the first three components are transmission rates, the next three
are inverse mean transition times, $\tau$ is the hospitalization parameter,
and $p_{H}$ denotes the hospitalization probability.
Only $\{\beta_{I},\beta_{F},\beta_{H},\gamma_{I},\gamma_{H},\tau,p_{H}\}$
enter the reproduction number; the incubation rate parameter
$\gamma_{E}$ is decision-relevant for other models but does not affect
$\mathcal R_{0}$ itself.

Following \cite{riley}, the deterministic surrogate of the basic reproduction number is
\begin{equation}
\label{eq:R0_det}
\begin{aligned}
&\mathcal R_{0}^{\mathrm{det}}(\boldsymbol{\theta})=
\frac{\beta_{I}}{\gamma_{I}}+
\frac{\beta_{H}\tau}{\gamma_{I}\gamma_{H}}+
\frac{\beta_{F}(1-p_{H})}{\delta}, \\&\quad
\delta = 0.5\ \mathrm{d}^{-1}(\delta^{-1}=2\ \text{days}).
\end{aligned}
\end{equation}
The simulator adds contact variability
$\chi=-10+20u+\zeta$, where $u\sim\mathcal U[0,1]$ and
$\zeta\sim\mathcal N(0,1)$, together with observation noise
$\varepsilon\sim\mathcal N(0,1)$. Its output is
$Y(\boldsymbol{\theta},\chi,\varepsilon)
=\mathcal R_{0}^{\mathrm{det}}(\boldsymbol{\theta})+\chi+\varepsilon$.
The additive terms have zero mean, so the expected simulator output is
$\mathcal R_{0}^{\mathrm{det}}(\boldsymbol{\theta})$.
The search domain is the axis-aligned box
\(0.5\boldsymbol{\theta}_{0} \le \boldsymbol{\theta} \le
 4\boldsymbol{\theta}_{0}\)
around the nominal parameter
\(\boldsymbol{\theta}_{0} =
 [0.174,0.174,0.016,1/9.5,1/7.5,1/15.8,1/1.2,0.325]^{\top}\).

Table~\ref{tab:ebola_results} summarizes the experimental
results for the Ebola--Liberia benchmark. All solvers adopt
an early-stop threshold of $\mathcal R_{0}^{\mathrm{target}}=0.5$.
Optimization terminates when the prescribed target
$\mathcal R_{0}<0.5$ is attained or the evaluation budget
is exhausted. SSD-AdaSTORM, SSD-STORM, LGSO-SGD, and
BO-RBF achieve a success rate of $100\%$ across the
reported trials, whereas \textsc{StoDARS} yields
a success rate of $50\%$. 

We used a three-stage hyperparameter search, comprising a pilot grid,
a local random search, and a final selection of fixed settings. The
parameters and values considered for the compared methods are summarized
in Tables~\ref{tab:pilot_grid} and~\ref{tab:final_hypers}.

\begin{table}[t]
  \setlength{\tabcolsep}{3pt}
  \centering
  \footnotesize
  \caption{Factor levels used in the $3\times3$ pilot grids.
  For BO--RBF, the mid-level length scale is
  $\ell_{0}^{*}=0.5\overline{\Delta\theta}$
  (Ebola: $\ell_{0}^{*}\approx0.40$).}
  \label{tab:pilot_grid}
  \begin{tabular}{lcccc}
    \toprule
    Solver & Hyperparameter & Low & Mid & High \\
    \midrule

    \multirow{2}{*}{\textsc{LGSO-SGD}}
      & Adam learning rate $\eta$
      & 0.012 & 0.023 & 0.046 \\
      & Neighborhood radius $\varepsilon$
      & 0.25 & 0.50 & 0.75 \\

    \midrule

    \multirow{2}{*}{\textsc{SSD-STORM}}
      & Base step-size parameter $k_{0}$
      & 0.025 & 0.050 & 0.100 \\
      & Subspace dimension $\ell$
      & 2 & 3 & 4 \\

    \midrule

    \textsc{SSD-AdaSTORM}
      & Subspace dimension $\ell$
      & 2 & 3 & 4 \\

    \midrule

    \multirow{2}{*}{\textsc{BO-RBF}}
      & Length scale $\ell_{0}$
      & $0.5\ell_{0}^{*}$
      & $\ell_{0}^{*}$
      & $2\ell_{0}^{*}$ \\
      & Kernel variance $\sigma_{0}^{2}$
      & 0.25 & 1.00 & 4.00 \\

    \midrule

    \multirow{2}{*}{\textsc{StoDARS}}
      & $\Delta_0$
      & 0.02 & 0.05 & 0.10 \\
      & $n_s$
      & 1 & 2 & 3 \\

    \bottomrule
  \end{tabular}
\end{table}

\begin{table}[t]
  \centering
  \caption{Final hyperparameters obtained after the
           random-search stage. These settings are exactly those used
           in all results reported in Section~\ref{subsec:ebola}.}
  \label{tab:final_hypers}
  \begin{tabular}{ll}
    \toprule
    Solver & Selected configuration\\
    \midrule
    \textsc{LGSO-SGD}
      & $\eta = 0.023,\varepsilon = 0.50$\\[2pt]
    \textsc{SSD-STORM}
      & $k_{0} = 0.050,\ell = 2$\\[2pt]
    \textsc{SSD-AdaSTORM}
      & $\ell = 2$\\[2pt]
    \textsc{BO-RBF}
      & $\ell_{0} = 0.5\ell_{0}^{*},\sigma^{2}_{0} = 1.0$\\[2pt]
    \textsc{StoDARS}
      & $\Delta_0 = 0.05,\ n_s = 1$\\
    \bottomrule
  \end{tabular}
\end{table}

\paragraph*{Intrinsic length scale \boldmath$\ell_{0}^{*}$ }
We choose the middle BO-RBF kernel length scale in
Table~\ref{tab:pilot_grid} from the side lengths of the search domain.  Let the box constraints be
$\bigl[\tfrac12\boldsymbol\theta_{0},4\boldsymbol\theta_{0}\bigr]$ in dimension $d=8$.  Each coordinate has side length
$4\theta_{0,i}-0.5\theta_{0,i}=3.5\theta_{0,i}$, so the
average side length is
\begin{equation}
  \overline{\Delta\theta}
  = \frac{1}{d}\sum_{i=1}^{d}\bigl(4\theta_{0,i}-0.5\theta_{0,i}\bigr)
  = \frac{3.5}{d}\sum_{i=1}^{d}\theta_{0,i}.
\end{equation}
We set
\(
  \ell_{0}^{*}=0.5\overline{\Delta\theta}
  \quad\Longrightarrow\quad
  \ell_{0}^{*}\approx 0.40\ \text{for the Ebola box},
\) and choose the ``Low'' and ``High'' pilot levels as
$0.5\ell_{0}^{*}=0.20$ and $2\ell_{0}^{*}=0.80$,
respectively.   These values scale the pilot grid to the width of the search domain. 
\begin{enumerate}  
  \item \textbf{Pilot grid.}  
        A $3\times3$ factorial grid was based on common defaults from the literature.  
        We ran every grid point five times using different random seeds for \num{100} simulator calls.  
        Performance was measured by the median best-so-far value of $\mathcal R_{0}$. The configuration with the lowest median value was selected.  
  \item \textbf{Local random search.}  
        Around each selected pilot configuration, we created a $20$-point Latin-hypercube sample whose ranges covered $\pm25\%$ of the pilot values.  
        Each of the $20$ configurations was evaluated five times using \num{100} calls per run.  
  \item \textbf{Freezing the settings.}  
        The final configuration was selected using the area under the best-so-far curve (AUC) across the $20\times5$ runs and was held fixed in the performance comparisons reported in Table~\ref{tab:ebola_results}.  
\end{enumerate}

This procedure provides a common basis for selecting the hyperparameters used in Table~\ref{tab:ebola_results}. 
Among the stochastic simulation-based methods,
\textsc{SSD-AdaSTORM} required the fewest median simulator calls
to reach the target, $112.5$, compared with $260$ for
SSD-STORM and $600$ for LGSO-SGD.
This corresponds to reductions of approximately
$56.7\%$ and $81.3\%$ in median simulator calls
relative to SSD-STORM and LGSO-SGD, respectively.

In contrast, the random-subspace direct-search baseline
StoDARS yielded
a success frequency of $50\%$.  Among its successful trials,
StoDARS required $1622.5$ median simulator calls
to reach the target, substantially exceeding the
corresponding evaluation requirements of SSD-AdaSTORM,
SSD-STORM, and LGSO-SGD.  BO-RBF achieved the lowest objective value,
$\mathcal R_0=0.40113$, although its median calls-to-target
amounted to $957$ deterministic objective evaluations.
Among the methods using stochastic observations,
\textsc{SSD-AdaSTORM} therefore attains the target with the fewest
median calls in the reported trials. The BO-RBF count refers to
evaluations of the deterministic objective.

\begin{table}[t]
  \caption{Ebola--Liberia benchmark
           (\emph{early-stop threshold $\mathcal R_{0}<0.5$}).}
  \label{tab:ebola_results}
  \centering
  \footnotesize
  \setlength{\tabcolsep}{4pt}
  \begin{tabular}{@{}lcccc@{}}
    \toprule
    Method & Success (\%) & Med. calls &
    Best $\mathcal R_0$ & Med. time (s) \\
    \midrule
    \textbf{SSD-STORM}
        & \textbf{100} & \textbf{260}
        & $\mathbf{0.4894}$ & \textbf{109.08} \\
    \textbf{SSD-AdaSTORM}
        & \textbf{100} & \textbf{112.5}
        & $\mathbf{0.4510}$ & \textbf{44.52} \\
    LGSO-SGD
        & 100 & 600 & $0.4729$ & 186.24 \\
    BO-RBF
        & 100 & 957 & $0.4011$ & 19.17 \\
    StoDARS
        & 50 & 1622.5 & $0.4891$ & 0.1288 \\
    \bottomrule
  \end{tabular}
\end{table}

\subsection{Stochastic Wind-Farm Yaw Optimization Using FLORIS}
\label{subsec:floris}

We next consider stochastic wind-farm yaw control using
FLORIS~\cite{floris}, a simulation framework based on steady-state
engineering wake models. The environmental variables are the wind
direction, wind speed, and turbulence intensity, and the objective is
to maximize expected farm power over their joint distribution.

We use FLORIS version~4.7 with the official empirical-Gaussian
wake-model configuration and NREL 5-MW turbines. The wind farm consists
of 81 turbines arranged in a $9\times9$ square layout with $630$~m
spacing in both coordinate directions. The resulting farm spans
$5040$~m in each coordinate direction. The optimization variable is
\(
\mathbf{x}\in\mathbb{R}^{81}
\),
with one design variable associated with each turbine. We map each
design variable to a bounded physical yaw angle according to
\begin{equation}
    \gamma_i(\mathbf{x})
    =
    25\tanh(x_i),
    \qquad i=1,\ldots,81,
    \label{eq:floris-yaw-map}
\end{equation}
so that
\(
-25^\circ<\gamma_i(\mathbf{x})<25^\circ
\)
for finite $x_i$. The initial point is
\(
\mathbf{x}_0=\mathbf{0}
\),
which corresponds to the conventional zero-yaw configuration.

The environmental state is represented by
\begin{equation}
    \mathbf{a}=(\theta,U,I),
\end{equation}
where $\theta$ denotes the wind direction, $U$ the wind speed, and
$I$ the turbulence intensity. We use the discrete distributions
\begin{align}
    \theta
    &\in
    \{265^\circ,270^\circ,275^\circ\},
    &
    p_{\theta}
    &=
    \{0.20,0.50,0.30\},
    \label{eq:floris-wd}
    \\
    U
    &\in
    \{7,8,9\}\ {\rm m/s},
    &
    p_U
    &=
    \{0.25,0.50,0.25\},
    \label{eq:floris-ws}
    \\
    I
    &\in
    \{0.06,0.10\},
    &
    p_I
    &=
    \{0.75,0.25\}.
    \label{eq:floris-ti}
\end{align}
The three environmental components are sampled independently according
to these distributions. Their Cartesian product therefore contains
$3\times3\times2=18$ environmental states, with joint probability
\begin{equation}
    q(\theta,U,I)
    =
    p_{\theta}(\theta)
    p_U(U)
    p_I(I).
    \label{eq:floris-env-dist}
\end{equation}
The objective therefore averages wind-farm performance over these
operating conditions.

For a design $\mathbf{x}$ and environmental realization $\mathbf{a}$,
FLORIS returns the power generated by each turbine. Expressing turbine
power in MW, we define the corresponding farm power as
\begin{equation}
    P_{\mathrm{farm}}(\mathbf{x},\mathbf{a})
    =
    \sum_{i=1}^{81}
    P_i(\mathbf{x},\mathbf{a}),
    \label{eq:floris-farm-power}
\end{equation}
where $P_i(\mathbf{x},\mathbf{a})$ denotes the power produced by the
$i$th turbine. The optimization objective is the negative expected
farm power,
\begin{equation}
    F(\mathbf{x})
    =
    -
    \mathbb{E}_{\mathbf{a}\sim q}
    \left[
        P_{\mathrm{farm}}(\mathbf{x},\mathbf{a})
    \right],
    \label{eq:floris-objective}
\end{equation}
where $F(\mathbf{x})$ is measured in MW. Consequently, minimizing
\eqref{eq:floris-objective} is equivalent to maximizing the expected
farm power over the environmental distribution.

Conditional on a fixed pair $(\mathbf{x},\mathbf{a})$, the FLORIS
evaluation is deterministic. The randomness of each objective observation arises from sampling
the environmental state $\mathbf{a}$
according to the distribution $q$. This gives an instance of~\eqref{prob} with a deterministic conditional
simulator and a random environment.

We compare \textsc{SSD-STORM}, \textsc{SSD-AdaSTORM},
\textsc{LGSO-SGD}, \textsc{BO-RBF}, and \textsc{StoDARS}.
All methods start from the same zero-yaw configuration and are assigned
a common upper budget of $9000$ training FLORIS evaluations. For both
proposed methods, the random-subspace dimension is fixed at
\(
\ell=27
\),
so that, with $d=81$,
\(
\alpha=d/\ell=3
\).
For \textsc{StoDARS}, the polling-subspace dimension is
$p=27$.

During optimization, environmental realizations are sampled according
to \eqref{eq:floris-env-dist}. In addition, we evaluate the exact
discrete expectation over all $18$ environmental states for monitoring,
reporting, and gain-based stopping. These exact-expectation evaluations
do not enter the stochastic optimization updates and are excluded from
the common training-evaluation budget. Thus, the reported training
counts exclude the additional FLORIS evaluations used for monitoring
and stopping. Let
\begin{equation}
    \overline{P}(\mathbf{x})
    =
    \mathbb{E}_{\mathbf{a}\sim q}
    \left[
        P_{\mathrm{farm}}(\mathbf{x},\mathbf{a})
    \right]
    \label{eq:floris-expected-power}
\end{equation}
denote the exact expected farm power over the $18$ environmental
states. The zero-yaw configuration gives
\begin{equation}
    P_0
    =
    \overline{P}(\mathbf{x}_0)
    =
    84.24876295~\mathrm{MW}.
    \label{eq:floris-p0}
\end{equation}
To quantify improvement relative to this common reference, we report
the nonnegative expected-power gain
\begin{equation}
    G(\mathbf{x})
    =
    \max
    \left\{
        0,
        100
        \frac{
            \overline{P}(\mathbf{x})-P_0
        }{
            P_0
        }
    \right\}.
    \label{eq:floris-gain}
\end{equation}
Thus, $G(\mathbf{x})>0$ indicates an increase in expected farm power
relative to the zero-yaw configuration, whereas a returned solution
that does not improve upon the zero-yaw reference is assigned a
reported gain of $0\%$.

Table~\ref{tab:floris-results} summarizes the results. Both proposed
methods attain the target expected-power gain of $0.43\%$ in $100\%$
of the reported trials. \textsc{SSD-AdaSTORM} uses a median of $2970$
training evaluations and has the largest reported median power,
$84.67$~MW, and best gain, $0.7298\%$. \textsc{SSD-STORM} uses a
median of $7260$ training evaluations and has a reported median power
of $84.615$~MW. \textsc{LGSO-SGD} reaches the target in $33.3\%$ of
the trials, with $4890$ median training evaluations and a reported
median power of $84.64$~MW. Neither \textsc{StoDARS} nor
\textsc{BO-RBF} attains the target in the reported trials. These results
show that the proposed methods can reach the prescribed power target
under environmental variability, with \textsc{SSD-AdaSTORM} using fewer
training evaluations than \textsc{SSD-STORM} in these trials.

For context, the FLORIS study in~\cite{wes-9-219-2024} reports annual
energy production (AEP) gains of approximately $0.4\%$--$1.7\%$ across
15 U.S. wind plants. The layout and wake-steering co-design study
in~\cite{wes-9-2113-2024} reports AEP gains of approximately
$0.3\%$--$0.4\%$ for a 16-turbine wind farm. These studies motivate the
interest in modest power improvements. Their annual energy metrics
and wind distributions differ from the expected-power metric and
18-state distribution used here, so the reported percentages are not
direct performance comparisons.

\begin{table}[t]
  \caption{Performance over multiple independent trials on the stochastic FLORIS yaw-control
           benchmark (\emph{target expected-power gain $\geq 0.43\%$}).}
  \label{tab:floris-results}
  \centering
  \footnotesize
  \setlength{\tabcolsep}{4pt}
  \begin{tabular}{@{}lcccc@{}}
    \toprule
    Method &
    \shortstack{Success\\(\%)} &
    \shortstack{Med.\\calls} &
    \shortstack{Med. power\\(MW)} &
    \shortstack{Best gain\\(\%)} \\
    \midrule

   SSD-STORM
        & \textbf{100}
        & 7260
        & 84.61468
        & 0.4438 \\

    \textbf{SSD-AdaSTORM}
        & \textbf{100}
        & \textbf{2970}
        & \textbf{84.66644}
        & \textbf{0.7298} \\

      LGSO-SGD
        & 33.3
        & 4890
        & 84.63898
        & 0.4632 \\

    BO-RBF
    & 0
    & --
    & --
    & 0.1980 \\ 
    StoDARS
        & 0
        & --
        & --
        & 0.0368 \\

    \bottomrule
  \end{tabular}
\end{table}

We applied the same two-stage hyperparameter search to
\textsc{LGSO-SGD}, \textsc{SSD-STORM},
\textsc{SSD-AdaSTORM}, \textsc{BO-RBF},
and \textsc{StoDARS} before conducting the
final FLORIS performance evaluations.

\begin{enumerate}

\item \textbf{Coarse hyperparameter search.}
Ten hyperparameter configurations were generated
from the broad search ranges specified in
Table~\ref{tab:floris_hpt_ranges}. Continuous
parameters were sampled using a Latin hypercube
design, while categorical parameters were sampled
from their prescribed candidate sets. Each
configuration was evaluated using a budget of
$3000$ FLORIS training evaluations, irrespective
of the optimizer. To compare the hyperparameter configurations using
a common performance measure, we used the exact
expected farm-power objective
\[
F(\mathbf{x})
=
-\mathbb{E}_{\mathbf{a}}
\left[
P_{\mathrm{farm}}(\mathbf{x},\mathbf{a})
\right]
=
-\sum_{j=1}^{18}
\pi_j
P_{\mathrm{farm}}(\mathbf{x},\mathbf{a}_j),
\]
where
$\mathbf{a}_j=(\theta_j,U_j,I_j)$ denotes the
$j$th environmental state and $\pi_j$ denotes its
joint probability, with
\(
\sum_{j=1}^{18}\pi_j=1.
\)
Thus, minimizing $F(\mathbf{x})$ is equivalent
to maximizing the expected farm power. For a given hyperparameter configuration
$\boldsymbol{\lambda}$ and independent run $r$,
we define
\(
F_{\min}^{(r)}(\boldsymbol{\lambda})
\triangleq
\min_{k}
F\left(
\mathbf{x}_{k}^{(r)}(\boldsymbol{\lambda})
\right),
\)
where
$\mathbf{x}_{k}^{(r)}(\boldsymbol{\lambda})$
denotes the sequence of monitored designs generated
during that optimization run. The exact
$18$-state evaluations used to compute
$F(\mathbf{x})$ were employed only for monitoring
and hyperparameter assessment; they were excluded
from the $3000$-evaluation training budget and
were not used to construct the optimization updates. The hyperparameter configurations producing the
smallest values of $F_{\min}$ were used to identify
the most promising portions of the search space
for the second-stage search.

\item \textbf{Narrow TPE-based search.}
The search space was restricted using the three
best-performing configurations obtained in the
coarse stage, and a $30$-trial tree-structured
Parzen estimator (TPE) search was then performed
using Optuna v3.5. Each candidate configuration
was evaluated using the same $3000$-evaluation
training budget and the same random-seed policy
adopted in the coarse stage. Each candidate hyperparameter configuration was
evaluated over three independent runs. Its tuning
score was defined as
\(
\widetilde{F}_{\min}(\boldsymbol{\lambda})
=
\operatorname{median}_{r=1,2,3}
F_{\min}^{(r)}(\boldsymbol{\lambda}).
\)
The configuration yielding the smallest
$\widetilde{F}_{\min}$ was selected and then
held fixed during the final FLORIS performance
evaluations.

\end{enumerate}

Table~\ref{tab:floris_hpt_ranges} presents the
coarse hyperparameter search ranges considered
for the optimizers. Logarithmic sampling
was employed for scale-dependent parameters,
whereas linear or categorical sampling
was used for the remaining parameters.
Since the FLORIS yaw-control problem has
design dimension $d=81$, the candidate
random-subspace dimensions were chosen as
$\ell\in\{26,27,28\}$. For \textsc{StoDARS},
the polling-subspace dimension was set equal
to the corresponding SSD subspace dimension
when comparing random-subspace configurations.

\begin{table}[t]
\caption{Coarse hyperparameter search ranges
considered for the optimizers in the
FLORIS wind-farm benchmark. Logarithmically
sampled ranges are marked ``log''.}
\label{tab:floris_hpt_ranges}
\centering
\footnotesize
\setlength{\tabcolsep}{4pt}
\begin{tabular}{@{}lcc@{}}
\toprule
\textbf{Parameter}
& \textbf{Range}
& \textbf{Scale} \\
\midrule

LGSO learning rate $\eta$
& $10^{-3}\text{--}10^{-1}$
& log \\

Neighborhood radius $\varepsilon$
& $0.05\text{--}1$
& linear \\

SSD-STORM step-size constant $k$
& $10^{-2}\text{--}1$
& log \\

Subspace dimension $\ell$
& $\{26,27,28\}$
& categorical \\

BO-RBF initial length scale
$\ell_{\mathrm{BO},0}$
& $10^{-1}\text{--}10^{1}$
& log \\

BO-RBF initial signal variance
$\sigma_{f,0}^{2}$
& $10^{-1}\text{--}10^{2}$
& log \\

StoDARS initial step size $\Delta_0$
& $\{0.05,0.1,0.5,1\}$
& categorical \\

StoDARS sample size $n_s$
& $\{1,2,4,6\}$
& categorical \\

\bottomrule
\end{tabular}
\end{table}

The hyperparameters selected through the
two-stage tuning procedure were subsequently
fixed during the final performance evaluations.
Unlike the tuning stage, the final comparison
used a common budget of at most $9000$
training FLORIS evaluations for every method.

For the three GAN-based surrogate methods,
namely \textsc{LGSO-SGD},
\textsc{SSD-STORM}, and
\textsc{SSD-AdaSTORM}, the common
Cram\'er-GAN architecture and training
settings were held fixed during the final
comparison. The surrogate was trained for
$400$ epochs with mini-batch size $32$,
learning rate $8\times10^{-4}$, and Adam
parameters
$(\beta_1,\beta_2)=(0.5,0.999)$.
The gradient-penalty weight, critic hidden
dimension, and latent dimension were fixed
at $10$, $256$, and $8$, respectively.
The selected method-specific
hyperparameters are summarized in
Table~\ref{tab:floris_hpt_final}.

\begin{table}[t]
\caption{Final hyperparameter configurations
used in the FLORIS wind-farm performance
experiments. A dash indicates an unused
parameter. Common GAN architecture and
training settings are held fixed.}
\label{tab:floris_hpt_final}
\centering
\footnotesize
\setlength{\tabcolsep}{3.5pt}
\resizebox{\columnwidth}{!}{%
\begin{tabular}{@{}lcccccc@{}}
\toprule

\multirow{2}{*}{Optimizer}
& \multicolumn{3}{c}{LGSO family}
& \multicolumn{2}{c}{BO-RBF}
& \multicolumn{1}{c}{StoDARS} \\

\cmidrule(lr){2-4}
\cmidrule(lr){5-6}
\cmidrule(lr){7-7}

& $\eta$
& $\varepsilon$
& $k/\ell$
& $\ell_{\mathrm{BO},0}$
& $\sigma_{f,0}^{2}/\mathrm{jitter}$
& $\Delta_0/n_s$ \\

\midrule

LGSO-SGD
& $0.1$
& $0.2$
& --
& --
& --
& -- \\

SSD-STORM
& --
& $0.2$
& $0.4/27$
& --
& --
& -- \\

SSD-AdaSTORM
& --
& $0.2$
& $\text{--}/27$
& --
& --
& -- \\

BO-RBF
& --
& --
& --
& $0.8$
& $1/10^{-10}$
& -- \\

StoDARS
& --
& --
& --
& --
& --
& $0.1/6$ \\

\bottomrule
\end{tabular}%
}
\end{table}

\section{Conclusion}\label{sec:conclusion}
In this work, we developed \textsc{SSD-STORM} and \textsc{SSD-AdaSTORM} for stochastic non-convex black-box optimization with expensive simulator evaluations and unavailable gradients. The proposed methods combine local generative surrogate modeling, random-subspace descent, and recursive gradient tracking. A common local surrogate is trained around two successive iterates in an affine space of dimension at most $\min\{d,\ell+1\}$, while the gradient estimates use $\ell$ sampled directions. Resampling these directions allows the iterates to explore the ambient parameter space. Under the stated assumptions, the methods attain iteration complexities of $\Ot(\alpha/\epsilon^2+\alpha\sigma/\epsilon^3)$ and $\cO(\alpha/\epsilon^3)$, respectively. Experiments on stochastic Rosenbrock and submanifold quadratic benchmarks, an elliptic PDE inverse problem, the Ebola--Liberia benchmark, and stochastic wind-farm yaw optimization show that the proposed methods can attain prescribed targets with fewer simulator evaluations than the considered baselines. These results support the use of local subspace surrogates for simulation-based optimization across different dimensions and sources of uncertainty.

\appendices
\section{Empirical Assessment of Assumption \ref{as-var}}\label{app:oracle-assessment}
We numerically examine the gradient-estimation properties in \eqref{gbt-unbiased}--\eqref{gbt-diff} for the GAN surrogate used in our experiments. We consider the stochastic Rosenbrock problem with $d=10$ and $\ell=3$, and independently train multiple GAN surrogates at randomly selected reference points.

\begin{figure}[htb]
    \centering
    \includegraphics[width=\columnwidth]{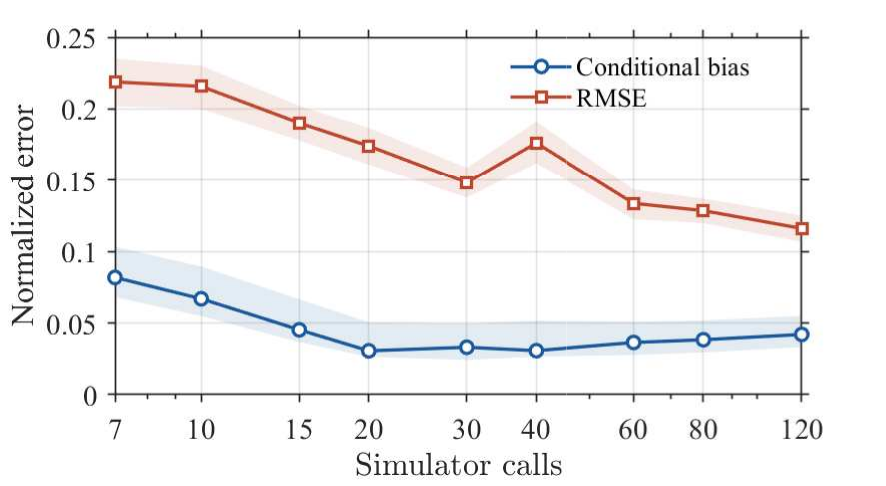}
    \caption{\small Bias and RMSE with increasing number of simulator calls. Shaded regions indicate 95\% bootstrap confidence intervals.}
    \label{bias-rmse}
\end{figure}

Fig. \ref{bias-rmse} shows the normalized conditional bias and root-mean-square estimation error (RMSE) of $\bar{\g}_t$ against the number of simulator observations used for surrogate training. Both quantities decrease as more observations are used, with the bias remaining considerably smaller than the RMSE. The observed bias is small but nonzero, as can occur with finite-data surrogate training. These results indicate that the systematic error decreases with additional training data on this benchmark; they do not establish the exact conditional unbiasedness required by \eqref{gbt-unbiased}.

\begin{figure}[htb]
    \centering
    \includegraphics[width=\columnwidth]{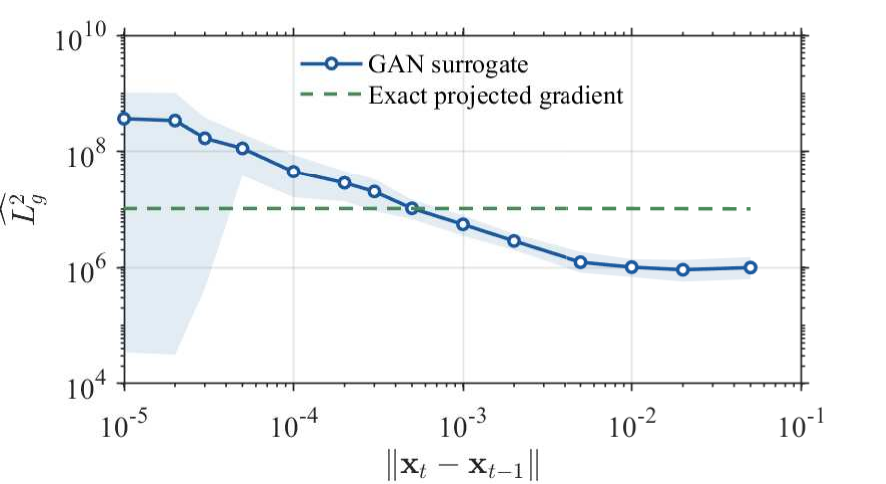}
    \caption{\small Estimated smoothness parameter in \eqref{eq-lg2}. Shaded regions indicate 95\% bootstrap confidence intervals.}
    \label{lg2}
\end{figure}

Next, to examine the mean-square smoothness condition in \eqref{gbt-diff}, we consider the quantity 
\begin{align}\label{eq-lg2}
    \widehat{L_g^2} = \frac{d\max_j\EE_t|\bar{g}_{t,j}-\bar{g}_{t-1\mid t,j}|^2}{\norm{\x_t-\x_{t-1}}^2}
\end{align}
which must be bounded by $L_g^2$ under \eqref{gbt-diff}. Fig.~\ref{lg2} plots this quantity against $h$, together with the corresponding value for exact projected gradients. The estimates vary, particularly for small $h$, but remain bounded over the tested range and are often smaller than the exact-gradient reference. This provides empirical evidence for controlled gradient differences over the sampled points and separations. 

These observations motivate the oracle conditions used in the analysis. They are limited to one benchmark and a finite set of sampled points, and do not establish the assumptions for the learned surrogate at every iteration.

\section{Proof of \eqref{eq-storm-rate}}\label{lem-mt}
Using Lemma~\ref{lem-var} and the parameter choices in \eqref{eq-storm-kcw}, we show that \eqref{storm-mt} implies \eqref{eq-storm-rate}.

It can be seen from the expression of $M_T$ in \eqref{storm-mt} that $M_T\geq G^2/L$. For the sake of brevity, let us denote 
	\begin{align}
		\Delta_T:=\left(\sum_{t=1}^T \norm{\nabla f(\x_t)}^2\right)^{1/2}.
	\end{align}
	Since $\hx$ is uniformly selected from $\{\x_1, \ldots, \x_T\}$, we have 
	\begin{align}
		\EE\norm{\nabla f(\hx)} &= \tfrac{1}{T}\sum_{t=1}^{T}\EE\norm{\nabla f(\x_t)} \leq \frac{1}{\sqrt{T}}\EE\Delta_T\label{efx}
	\end{align}
	where we have used the Cauchy-Schwarz inequality, and so
	\begin{align}
		(\EE\Delta_T)^2 &\leq \EE[\eta_T\Delta_T^2]\EE[\eta_T^{-1}] \leq \sum_{t=1}^T\EE[\eta_t \norm{\nabla f(\x_t)}^2]\EE[\eta_T^{-1}]\nonumber\\
		& \leqtext{\eqref{para-storm}} \frac{M_T}{k}\EE[(w+\sum_{t=1}^T\norm{\g_t}^2)^{1/3}] \\
		&\leq \frac{M_Tw^{1/3}}{k} + \frac{M_T}{k}\EE[(\sum_{t=1}^T\norm{\g_t}^2)^{1/3}]\label{deltbound}
	\end{align}
	where we have used the subadditivity of $x^{1/3}$. Substituting the parameters, the first term is simply $M_Tw^{1/3}/k = 4\alpha L M_T$. The second term can be bounded by using an inequality for the sum of nonnegative random variables from \cite{Osekowski2010} for $p = 1/3$:
	\begin{align}
		&\EE\Big[(\sum_{t=1}^T\norm{\g_t}^2)^{1/3}\Big] \leq 3^{1/3}\EE\Big[(\sum_{t=1}^T\Et{\norm{\g_t}^2})^{1/3}\Big] \\
		&\leqtext{\eqref{gt-norm}} (3\alpha)^{1/3}\EE[(\Delta_T^2 + (T)\sigma^2)^{1/3}] \\
		&\leq (3\alpha)^{1/3}\left(\EE[\Delta_T^{2/3}] + (T\sigma^2)^{1/3}\right) \\
		&\leq (3\alpha)^{1/3}\left((\EE\Delta_T)^{2/3} + T^{1/3}\sigma^{2/3}\right) 
	\end{align}
	where the last two inequalities use subadditivity of $x^{1/3}$ and concavity of $x^{2/3}$, respectively. Substituting into \eqref{deltbound} and noting that $\frac{\alpha^{1/3}}{k} = (\frac{\alpha}{G})^{2/3}L$, we obtain
	\begin{align}
		(\EE\Delta_T)^2 &\leq \frac{3^{1/3}LM_T\alpha^{2/3}}{G^{2/3}} (\EE\Delta_T)^{2/3} \nonumber\\
		&+ LM_T\left(4\alpha + 3^{1/3}\left(\tfrac{\alpha \sigma \sqrt{T}}{G}\right)^{2/3}\right)
	\end{align}
	Here, the first term on the right can be bounded using Young's inequality as
	\begin{align}
		\frac{3^{1/3}LM_T\alpha^{2/3}}{G^{2/3}} (\EE\Delta_T)^{2/3} \leq \frac{1}{3}(\EE\Delta_T)^2 + \frac{2}{3}\frac{3^{1/2}(LM_T)^{3/2}\alpha}{G}
	\end{align}
	which, upon substitution and rearrangement, gives
	\begin{align}
		(\EE\Delta_T)^2 &\leq \frac{3^{1/2}(LM_T)^{3/2}\alpha}{G} \nonumber\\
		&+ LM_T\Big(6\alpha + \frac{1}{2}\Big(\frac{9\alpha \sigma \sqrt{T}}{G}\Big)^{2/3}\Big)
	\end{align}
	Since $LM_T \geq G^2$, we can use $LM_T\leq (LM_T)^{3/2}/G$ to further simplify as 
	\begin{align}
		(\EE\Delta_T)^2 &\leq \frac{(6+\sqrt{3})(LM_T)^{3/2}\alpha}{G} + \frac{LM_T}{2}\Big(\frac{9\alpha \sigma \sqrt{T}}{G}\Big)^{2/3}
	\end{align}
	Taking square roots, using the subadditivity of $x^{1/2}$, and substituting into \eqref{efx}, we obtain
	\begin{align}
		\EE\norm{\nabla f(\hx)} & \leq \sqrt{6+\sqrt{3}}(LM_T)^{3/4}\left(\tfrac{\alpha}{GT}\right)^{1/2} \nonumber\\
		&+ \frac{(LM_T)^{1/2}}{\sqrt{2}}\Big(\frac{9\alpha \sigma }{GT}\Big)^{1/3} 
	\end{align}
	Using $\sqrt{6+\sqrt{3}} < 3$ and $\frac{9^{1/3}}{2^{1/2}} < 2$, we obtain the required inequality.

\section{Auxiliary Result for Theorem \ref{thm-adastorm}}
\begin{lemma}\label{lem-x-bound}
	For $x\geq0$, $\rho\in(0,1/3)$, and $A=\frac{4L}{\sqrt{1-3\rho}}$, we have
	\begin{align}
		-&\frac{1}{2}\min\{x,x^{1-\rho}\} + Ax^{1-2\rho} + A^2x^{1-3\rho} \nonumber\\
		& \leq \tfrac{5}{16}[4(1+A)]^{\frac{1-\rho}{\rho}} \leq \frac{2}{1-3\rho}[16(1+L)]^{\frac{1-\rho}{\rho}}\label{eq-x-bound}
	\end{align}
\end{lemma}
\begin{IEEEproof}
We split the proof into two cases. If $x^\rho \leq 4(1+A)$, then we can simply drop the nonpositive term and bound
\begin{align}
	-\frac{1}{2}\min&\{x,x^{1-\rho}\} + Ax^{1-2\rho} + A^2x^{1-3\rho} \nonumber\\
	&\leq Ax^{1-2\rho} + A^2x^{1-3\rho} \\
	&\leq A[4(1+A)]^{\frac{1-2\rho}{\rho}} + A^2[4(1+A)]^{\frac{1-3\rho}{\rho}}\\
	&\leq \tfrac{5}{16}[4(1+A)]^{\frac{1-\rho}{\rho}}
\end{align}
where we have simply used $A < 1+A$. In the case when $x^\rho \geq 4(1+A)$, we have $\min\{x,x^{1-\rho}\} = x^{1-\rho}$, so we get
\begin{align}
	\tfrac{1}{2}x^{1-\rho}&(-1 + 2Ax^{-\rho} + 2A^2x^{-2\rho}) \nonumber\\
	&\leq \tfrac{1}{2}x^{1-\rho}(-1+\tfrac{1}{2}+\tfrac{1}{8}) \leq 0
\end{align}
For $A = \frac{4L}{\sqrt{1-3\rho}}$, we note that $1+A \leq \frac{4(1+L)}{\sqrt{1-3\rho}}$ and $(1-3\rho)^{-\frac{1-3\rho}{2\rho}} \leq e^{3/2} < 5$, so the second inequality follows. 
\end{IEEEproof}

\bibliographystyle{IEEEtran}
\bibliography{references}
\end{document}